\documentclass[11pt,reqno]{amsart}

\usepackage{amsbsy,amsfonts,amsmath,amssymb,amscd,amsthm,mathrsfs,verbatim,calc}
\usepackage{graphicx,epsfig,color,tikz}

\usepackage{enumitem}
\usepackage[a4paper,text={6.1in,8in},centering,includefoot,foot=1in]{geometry}
\usepackage[colorlinks=true,hypertexnames=false,linkcolor=blue,citecolor=green]{hyperref}

\small\normalsize
\theoremstyle{plain}

\newtheorem{theorem}{Theorem}[section]
\newtheorem{lemma}[theorem]{Lemma}

\newtheorem{proposition}[theorem]{Proposition}
\newtheorem{corollary}[theorem]{Corollary}

\theoremstyle{definition}

\newtheorem{remark}[theorem]{Remark}

\numberwithin{equation}{section}
\let\oldmarginpar\marginpar
\renewcommand\marginpar[1]{\-\oldmarginpar[\raggedleft\footnotesize \textcolor{red}{#1}]{\raggedright\footnotesize\textcolor{red}{#1}}}

\DeclareMathOperator{\diam}{diam}

\begin{document}
\title[Perfect strong Roman $k$-domination]{Perfect strong Roman $k$-domination}

\author[F. Khosh-Ahang  and S. Nazari-Moghaddam]{Fahimeh Khosh-Ahang Ghasr and Sakineh Nazari-Moghaddam}
\address{Department of Mathematics, Faculty of Sciences, Ilam University,
P.O.Box 69315-516, Ilam, Iran.
{\it Email addresses:} f.khoshahang@ilam.ac.ir, fahime$_{-}$khosh@yahoo.com,
s.nazarim@ilam.ac.ir and sakine.nazari.m@gmail.com.}
\begin{abstract}
In this paper, we investigate the perfect strong Roman $k$-domination number of complete bipartite graphs and trees. To ensure structural consistency with established variants such as perfect double Roman domination, we first formalize this parameter for odd integers $k$ and determine its exact value on complete bipartite graphs. Then for even $k$, we prove that the perfect strong Roman $k$-domination
number of any tree of order $n$ is at most $\frac{2kn}{5}$, and for
odd $k$ we establish the upper bound $\frac{3kn}{7} - E_{k}$, where $E_3=\frac{1}{7}$, $E_5=\frac{4}{7}$, and $E_k=\frac{k}{7}$ for odd integers $k\geq 7$;
in both cases, the extremal trees attaining the bound are completely
characterized. The core of our methodology relies on the introduction and structural analysis of a novel class of auxiliary graphs, 
which we term \textit{chelicerates}. We precisely determine the perfect strong Roman $k$-domination number for chelicerates, 
which in turn facilitates the characterization of the aforementioned bounds and yields to the exact value of the perfect strong Roman $k$-domination number for all rooted trees of height two. 
Collectively, these results unify and generalize the classical $\frac{2n}{5}$ bound for perfect Roman domination 
alongside recent advances in perfect double Roman domination.
\end{abstract}









\maketitle
\setcounter{tocdepth}{1}

\section{Introduction}

Domination in graphs is a foundational topic in discrete mathematics, with deep applications in resource allocation,
network monitoring, and facility location. The classical Roman domination model, introduced by Cockayne et al.\cite{coc}
and further developed by Stewart~\cite{Stewart}, proposes a defensive strategy where a vertex is either secured by a single legion
or, if undefended, must be adjacent to a vertex containing two legions. This paradigm has spawned numerous
variants---including Italian and Double Roman domination---as well as their ``perfect'' counterparts, which enforce strict neighborhood
constraints.

Perfect Roman domination~\cite{perfect2} and Perfect Italian domination~\cite{perfect1} have been extensively studied in the literature.
Recently, a unified framework parameterized by an integer $k \ge 2$, termed perfect strong Roman $k$-domination,
was introduced in~\cite{Fahimeh} to generalize these concepts. While the generalization for even integers $k$ is
straightforward, a natural extension to odd integers fails to capture the structural nuances of established cases, such as perfect double
Roman domination (which corresponds to $k=3$). To rectify this discrepancy and maintain consistency with prior result~\cite{perfect3}, we rigorously refine the definition of perfect strong Roman $k$-domination for odd integers in this paper.

Throughout this paper, $k \geq 2$ denotes an integer and $G = (V, E)$ denotes a finite, connected, simple graph of order 
$n$. The open neighborhood of a vertex $v \in V$ is denoted by $N_G(v)$, the closed neighborhood of $v$ is $N_G[v]=N_G(v)\cup \{v\}$, and its degree is $\deg_G (v) = |N_G(v)|$. 
For a subset $S \subseteq V$, let $G \setminus S$ denote the graph obtained by deleting the vertices of $S$ and 
their incident edges. If $S = \{v\}$, we simply write $G \setminus v$. 
Similarly, for a subgraph $H$ of $G$,  $G \setminus V(H)$ is denoted by $G \setminus H$.

We adopt standard terminology for rooted trees, including parents, children, grandchildren, descendants and height. 
For a rooted tree $T$ and a vertex $v \in V(T)$, let $T_v$ denote the subtree of $T$ induced by $v$ and all its descendants.

We also require the following specific graph classes. The \textit{path} on $n$ vertices is denoted by 
$P_n$. For a path $P_n$ with vertices $x_1, \dots, x_n$ and edges $x_ix_{i+1}$ ($1 \leq i \leq n-1$),
 we write $P_n = x_1 \dots x_n$. The diameter, $\diam (G)$, is the largest distance $d(u,v)$ for any vertices $u,v$ in $G$; and a path of length $\diam (G)$ is called a diametral path in $G$. The complete bipartite graph with 
 partite sets of sizes $m$ and $n$ is denoted by $K_{m,n}$. A \textit{star} on $n \geq 2$ vertices, denoted $K_{1,n-1}$, 
 is a tree with exactly one vertex of degree $n-1$ (the \textit{center}) and $n-1$ leaves. A \textit{double star} 
 $S_{r,s}$, for $r, s \geq 1$, is the tree obtained from two stars $K_{1,r}$ and $K_{1,s}$ by adding an edge joining their 
 centers. A \textit{healthy spider} is a tree obtained from a star $K_{1,t}$ ($t \geq 1$) by subdividing each edge 
 exactly once. A \textit{wounded spider} is a tree obtained from a star $K_{1,t}$ by subdividing at most $t-1$ edges, each exactly once. So every star is a wounded spider.

A function $f: V \to \{0, \dots, k\}$ assigns a \textit{value} $f(v)$ to each vertex $v \in V$. For \linebreak $i \in \{0, \dots, k\}$, let
$V_i = \{v \in V \mid f(v) = i\}$, allowing us to represent $f$ as $f = (V_0,  \dots, V_k)$. The \textit{weight} of $f$ is defined
as $\omega(f) = \sum_{v \in V} f(v)$. The function $f$ is a \textit{strong Roman $k$-dominating function} (abbreviated as $k$-SRDF) of $G$ if, for every vertex $u \in V$ with $f(u) < \frac{k}{2}$, $f(u) + \sum_{\substack{v \in N_G(u) \\ f(v) > \frac{k}{2}}} f(v) \geq k$. The function $f$ is a \textit{perfect strong Roman $k$-dominating function} (abbreviated as $k$-PSRDF) of $G$ if,
for every vertex $u \in V$ with $f(u) < \frac{k}{2}$, the following conditions hold.
\begin{equation*}
f(u) + \sum_{\substack{v \in N_G(u), f(v) > \frac{k}{2}}} f(v) = k \quad \text{when } k \text{ is even,}
\end{equation*}
and
\begin{equation*}
k \leq f(u) + \sum_{\substack{v \in N_G(u), f(v) > \frac{k}{2}}} f(v) \leq k+1 \quad \text{when } k \text{ is odd.}
\end{equation*}
The \textit{strong Roman $k$-domination number} of $G$ is
 $$\gamma_k^s(G) = \min \{ \omega(f) \mid f \text{ is a } k\text{-SRDF of } G \}.$$
The \textit{perfect strong Roman $k$-domination number} of $G$ is
 $$\gamma_k^{ps}(G) = \min \{ \omega(f) \mid f \text{ is a } k\text{-PSRDF of } G \}.$$
A $k$-PSRDF $f$ with $\omega(f) = \gamma_k^{ps}(G)$ is called a $\gamma_k^{ps}(G)$-function.
Since every $k$-PSRDF is a $k$-SRDF, it follows that $\gamma_k^s(G) \leq \gamma_k^{ps}(G)$. 
The primary objective of this paper is to establish sharp bounds for $\gamma_k^{ps}(T)$ when $T$ is a tree of order 
$n \geq 3$, thereby providing the perfect counterpart to the bounds for strong Roman $k$-domination given in \cite{Fahimeh2}.
 Notably, perfect strong Roman $2$-domination coincides precisely with the perfect Roman domination \cite{perfect2}, 
 and perfect strong Roman $3$-domination is equivalent to the perfect double Roman domination \cite{perfect3}. 
 Consequently, our results naturally generalize the foundational works in \cite{perfect3, perfect2}.

The remainder of this paper is organized as follows. In Section~2, we present refined values for the perfect strong Roman 
$k$-domination number of complete bipartite graphs. In Section~3, we establish our main results for trees 
with even parameters. Specifically, for every even integer $k \geq 2$, we prove that any tree $T$ of order $n \geq 3$ 
satisfies $ \gamma_k^{ps}(T) \le \frac{2kn}{5}$. Furthermore, we precisely characterize the extremal trees attaining this bound as 
 the $\{P_5\}$-branch graphs. A central tool in this endeavor is the introduction and structural analysis 
 of \textit{chelicerates}, a novel class of auxiliary graphs that naturally generalizes stars, healthy spiders, 
 and wounded spiders. We determine the exact perfect strong Roman $k$-domination numbers of chelicerates and so all rooted trees of height two for all $k \geq 2$ (Propositions~\ref{chel} and~\ref{chelodd} and Remark~\ref{remark4}).

In Section~4, we address the case of odd integers $k \geq 3$. We first establish a tight relationship between 
$\gamma_k^{ps}(G)$ and the perfect double Roman domination number, proving that
 $$0 \leq \gamma_k^{ps}(G) - \frac{k+1}{4} \gamma_3^{ps}(G) \leq \frac{k-3}{4} \min\{n, \gamma_3^{ps}(G)\}.$$ 
 Building upon the exact analysis of chelicerates, we prove that for any odd integer $k \geq 3$, 
 $\gamma_k^{ps}(T) \leq \frac{3kn}{7}-E_k$, where $E_3=\frac{1}{7}$, $E_5=\frac{4}{7}$ and $E_k=\frac{k}{7}$ for odd integers $k\geq 7$, and characterize the extremal trees attaining this bound.

Our methodology relies on decomposing trees into chelicerates and
combining their structural properties with inductive arguments.
Beyond substantially extending the existing theory of perfect
Roman-type domination, the techniques developed herein yield simpler
proofs of the main results in \cite{perfect3, perfect2}. Furthermore,
while the bounds for $k=2$ and $k=3$ were previously established in
\cite{perfect3, perfect2}, our unified approach generalizes them to
all integers $k$ with a shorter and more transparent proof. Moreover,
for $k=3$ and trees on $n \geq 3$ vertices for which $7 \mid 9n-1$ (or equivalently $n \stackrel{7}{\equiv} 4$),
our bound is slightly better than the bound $\frac{9n}{7}$ of
\cite{perfect3}. This ensures that the paper is entirely
self-contained, obviating the need to consult external references for
the foundational cases $k=2$ and $k=3$.

\section{Perfect strong Roman $k$-domination of complete bipartite graphs}

In this section, we adjust prior results to align with our refined definition for odd integers $k$.
It is readily observed that for any graph $G$ of order $n \geq 2$, $k \leq \gamma_k^{ps}(G) \leq \left\lceil \frac{k}{2} \right\rceil n$.
 The lower bound follows directly from the definition of a $k$-PSRDF, while the upper bound is achieved by assigning a value of
 $\lceil \frac{k}{2} \rceil$ to every vertex of $G$.

Due to our refinement of the $k$-PSRDF definition for odd integers, certain results from~\cite{Fahimeh} require adjustment.
Aside from the exceptions noted below, all results from~\cite{Fahimeh} remain valid under our updated framework.

\begin{remark}[Modification of {\cite[Remark 2.2(8)]{Fahimeh}}]\label{Remark1}
Let $k$ be an odd integer and let $f$ be a $k$-PSRDF of $G$. For any vertex $u \in V(G)$ with $0 < f(u) \leq \frac{k-1}{2}$,
there exists a unique vertex $v \in N_G(u)$ such that $f(v) \geq \frac{k+1}{2}$.
Furthermore, if $f(u) = 0$, then either there exists a unique neighbor $v$ of $u$ with $f(v)=k$,
or there exist exactly two neighbors $v_1, v_2$ of $u$ such that $f(v_1) = f(v_2) = \frac{k+1}{2}$.
\end{remark}

\begin{theorem}[Modification of {\cite[Theorem 3.1]{Fahimeh}}]\label{thm:bipartite}
Let $G$ be a complete bipartite graph with partite sets $A=\{u_1, \dots , u_m\}$ and $B=\{v_1, \dots , v_n\}$. Then
 $$\gamma_k^{ps}(G)=\begin{cases}
k, & m=1, n\geq 1; \\
\frac{3k}{2}, & k \text{ is even}, m=2, n\geq 2; \\
k+1, & k \text{ is odd}, m=2, n\geq 2; \\
2k, & \text{otherwise}.
\end{cases}$$
\end{theorem}
\begin{proof}
If $m=1$ and $n \geq 1$, assigning $f(u_1)=k$ and $f(v_i)=0$ for all $1 \leq i \leq n$ yields a $k$-PSRDF of weight $k$.
Since any $k$-PSRDF on $G$ has weight at least $k$, we obtain $\gamma_k^{ps}(G)=k$.

Now assume $m, n \geq 2$, and let $f$ be an arbitrary $\gamma_k^{ps}(G)$-function.
We consider the following cases based on the distribution of values less than $\frac{k}{2}$.

\noindent \textbf{Case 1.} $f(v) \geq \frac{k}{2}$ for all $v \in V(G)$.

Since $|V(G)| = m+n \geq 4$, it follows immediately that $\omega(f) \geq 4(\frac{k}{2}) = 2k$.

\noindent \textbf{Case 2.} $f(u_i) \geq \frac{k}{2}$ for all $1\leq i \leq m$, and $f(v_j) < \frac{k}{2}$ for some $1\leq j \leq n$.
\begin{itemize}
    \item \textit{Suppose $k$ is even.} Because of perfect strong Roman dominating constraint for $v_j$, exactly one vertex in $A$, say $u_1$,
    satisfies $f(u_1) > \frac{k}{2}$, while $f(u_i) = \frac{k}{2}$ for all $2 \leq i \leq m$.
    Consequently, $ \omega (f) \geq \left(f(v_j)+f(u_1)\right)+\sum_{i=2}^m f(u_i) = k + \frac{(m-1)k}{2}$.
    This yields
    $$ \omega (f) \geq \begin{cases}
    \frac{3k}{2}, & m=2; \\
    2k, & m \geq 3.
    \end{cases}$$

    \item \textit{Suppose $k$ is odd.} Then $f(u_i) \geq \frac{k+1}{2}$ for all $1\leq i \leq m$.
    Because the sum over the closed neighborhood of $v_j$ can be at most $k+1$, the partite set $A$ can contain at most two vertices.
    Thus, $m=2$, and by Remark~\ref{Remark1}, we must have $f(u_1)=f(u_2)=\frac{k+1}{2}$ and $f(v_j)=0$. Hence, $\omega(f) \geq k+1$.
\end{itemize}

\noindent \textbf{Case 3.} $f(u_i) < \frac{k}{2}$ and $f(v_j) < \frac{k}{2}$ for some $1\leq i\leq m$ and $1\leq j \leq n$.

Since $f(u_i)<\frac{k}{2}$ and $f(v_j)<\frac{k}{2}$, neither vertex can defend the other. Hence 
$$\omega(f)=(f(u_i)+\sum_{1\leq \ell\leq n,\ell\neq j}f(v_\ell))+(f(v_j)+\sum_{1\leq \ell\leq m,\ell\neq i}f(u_\ell)) \geq 2k.$$

The lower bounds established above are tight. If $m=2$, define $f$ by setting $f(u_1)=k$,
$f(u_2)=\frac{k}{2}$, and $f(v_j)=0$ for all $1 \leq j \leq n$ when $k$ is even; and $f(u_1)=f(u_2)=\frac{k+1}{2}$ with $f(v_j)=0$ for
all $1 \leq j \leq n$ when $k$ is odd.
In both subcases, $f$ is a $k$-PSRDF of weight $\frac{3k}{2}$ and $k+1$, respectively.
Finally, for all remaining configurations where the target value is $2k$, assigning $f(u_1)=f(v_1)=k$ and $f(v)=0$ for all other
vertices $v \in V(G)$ yields a $k$-PSRDF. This completes the proof.
\end{proof}

\section{Perfect strong Roman $k$-domination for even integers $k$}
Throughout this section $k$ is an even integer with $k\geq 2$. The following structural lemma is fundamental to our analysis of even parameters.
\begin{lemma}\label{even}
For any $\gamma_k^{ps}(G)$-function $f = (V_0, \dots, V_k)$, there exists an optimal $k$-PSRDF $f' = (V'_0, \dots, V'_k)$ of $G$ such that $V(G) = V'_0 \cup V'_{\frac{k}{2}} \cup V'_k$.
\end{lemma}
\begin{proof}
Let $f$ be a $\gamma_k^{ps}(G)$-function. Suppose there exists a vertex $u \in V(G)$ with $1 \leq f(u) < \frac{k}{2}$.
By definition, $u$ has a unique neighbor $v_u \in N_G(u)$ satisfying $f(v_u) > \frac{k}{2}$.
Similarly, for any other vertex $u' \in N_G(v_u)$ with $1 \leq f(u') < \frac{k}{2}$, $v_u$ is the unique neighbor of $u'$ with a value strictly greater than $\frac{k}{2}$.

We now construct a modified function $g: V(G) \to \{0, \dots, k\}$. Set $g(v_u) = k$ and $g(u')=0$ for
all $u' \in N_G(v_u)$ with $1 \leq f(u') < \frac{k}{2}$. For all remaining vertices
$v \in V(G)$, let $g(v) = f(v)$. This local alteration preserves the $k$-PSRDF property without increasing the total weight;
thus, $\omega(g) \leq \omega(f)$. By iteratively
applying this transformation to any vertex assigned a value strictly between $0$ and $\frac{k}{2}$,
we obtain a $\gamma_k^{ps}(G)$-function $f'=(V'_1, \dots , V'_k)$ with $V'_1 = \dots = V'_{\frac{k}{2} - 1} = \emptyset$.

Finally, we show that no vertex can be assigned a value strictly between $\frac{k}{2}$ and $k$ by $f'$. Suppose, for the sake of contradiction,
that $\frac{k}{2} < f'(y) < k$ for some $y\in V(G)$. Because $f'$ is an optimal function, there must
exist a neighbor $x \in N_G(y)$ such that $f'(x) < \frac{k}{2}$ (otherwise, reducing the value of $f'(y)$ to $\frac{k}{2}$ would yield a
lighter valid function). By our preceding assumption, $f'(x) = 0$, which in turn forces $f'(y) = k$ to satisfy the defining condition for $x$.
This contradicts $f'(y) < k$. Consequently, $V'_i = \emptyset$ for all $\frac{k}{2} < i < k$, and thus $V(G) = V'_0 \cup V'_{\frac{k}{2}} \cup V'_k$,
completing the proof.
\end{proof}

For even values of $k$, the perfect strong Roman $k$-domination number admits a remarkably simple formulation in terms
of the standard perfect Roman domination number.
\begin{theorem}\label{perfect strong.even}
For every even integer $k \geq 2$, $\gamma_k^{ps}(G) = \frac{k}{2}\gamma_2^{ps}(G)$.
\end{theorem}
\begin{proof}
Let $f=(V_0, \dots , V_k)$ be a $\gamma_k^{ps}(G)$-function. By Lemma \ref{even},
we may assume without loss of generality that $V(G) = V_0 \cup V_{\frac{k}{2}} \cup V_k$.
Consider the function $f'$ defined by the partition $(V'_0, V'_1, V'_2)$, where $V'_i = V_{\frac{ki}{2}}$ for $i \in \{0,1,2\}$.
Because the defining condition for a $k$-PSRDF scales linearly by a factor of $\frac{k}{2}$, $f'$ is immediately recognized as a $2$-PSRDF on $G$. Consequently,
\begin{align*}
\gamma_k^{ps}(G) = \omega(f) = \sum_{j=0}^{k} j|V_j|
= \sum_{i=0}^{2} \frac{ki}{2} \left|V_{\frac{ki}{2}}\right| = \frac{k}{2} \sum_{i=0}^{2} i|V'_i|
= \frac{k}{2}\omega(f') \geq \frac{k}{2}\gamma_2^{ps}(G).
\end{align*}

Conversely, let $g=(V_0, V_1, V_2)$ be a $\gamma_2^{ps}(G)$-function. Define the function $g'$ by the partition
 $(V'_0, \dots , V'_k)$, where $V'_{\frac{ki}{2}} = V_i$ for $i \in \{0,1,2\}$, and $V'_j = \emptyset$ for all other integers $j$.
By an analogous scaling argument, $g'$ satisfies the condition of a $k$-PSRDF on $G$. Therefore,
\begin{align*}
\frac{k}{2}\gamma_2^{ps}(G) = \frac{k}{2}\omega(g) = \frac{k}{2} \sum_{i=0}^{2} i|V_i|
= \sum_{i=0}^{2} \frac{ki}{2} \left|V'_{\frac{ki}{2}}\right| = \sum_{j=0}^{k} j|V'_j| = \omega(g') \geq \gamma_k^{ps}(G).
\end{align*}
Combining the two inequalities yields $\gamma_k^{ps}(G) = \frac{k}{2}\gamma_2^{ps}(G)$, as required.
\end{proof}

Recall that the \textit{rooted product} $H(\mathcal{K})$ of a graph $H$ by a family of rooted graphs $\mathcal{K}=\{K_x \ | \ x\in V(H)\}$ was defined in 1978, \cite{G+M}, as the union of $H$ and $K_x$s such that for each vertex $x$ of $H$ one should identify $x$ with the root of $K_x$. Now in accordance with \cite{Fahimeh2}, suppose $\mathcal{B}$ is a set of rooted graphs whose root is one of their centers. A graph $G$ is a \textit{$\mathcal{B}$-branch graph} if $G\cong H(\mathcal{K})$ for some connected graph $H$ such that $K_x$s belong to $\mathcal{B}$. In this case any $K_x$ is called a \textit{branch} of $G$. The subsequent results are immediate consequences of~\cite{perfect2} and Theorem~\ref{perfect strong.even}.
We emphasize that the graph $G$ in Corollary~\ref{lemma1} is not restricted to the class of trees.

\begin{corollary}\label{lemma1} (Compare \cite[Lemma 2]{perfect2}.)
Let $G$ be a $\{P_5\}$-branch graph, and let $x_1 x_2 x_3 x_4 x_5$ denote an arbitrary branch of $G$ isomorphic to $P_5$.
Then, for every even integer $k \ge 2$,
\begin{itemize}
  \item $\gamma_k^{ps}(G) = \frac{2kn}{5}$;
  \item there exists a $\gamma_k^{ps}(G)$-function $f^{*}$ such that
  $$f^{*}(x_2)=f^{*}(x_4)=0, \quad f^{*}(x_1)=f^{*}(x_5)=\frac{k}{2}, \quad f^{*}(x_3)=k;$$
  \item there exists a $\gamma_k^{ps}(G)$-function $f^{**}$ such that
  $$f^{**}(x_3)=f^{**}(x_5)=0, \quad f^{**}(x_1)=f^{**}(x_2)=\frac{k}{2}, \quad f^{**}(x_4)=k.$$
  \end{itemize}
\end{corollary}

\begin{corollary}\label{tree.even}(Compare \cite[Theorem 1]{perfect2}.)
If $T$ is a tree on $n \geq 3$ vertices, then $\gamma_k^{ps}(T) \leq \frac{2kn}{5}$ with equality holding if and only if $T$ is a $\{P_5\}$-branch graph.
\end{corollary}

\begin{remark}
Since $\gamma_k^s(G) \leq \gamma_k^{ps}(G)$, Corollary \ref{tree.even} recovers the bound established in \cite[Theorem 3.1]{Fahimeh2} for $k \in \{2,4,6\}$. Let $T$ be a tree of order $n\geq 3$. In conjunction with \cite[Theorem 3.4]{Fahimeh2}, Corollary \ref{tree.even} implies that for any $k \in \{2,4,6\}$, the equality $\gamma_k^s(T) = \frac{2kn}{5}$ holds if and only if $\gamma_k^{ps}(T) = \frac{2kn}{5}$. Finally, for any even integer $k > 8$ (resp. $k=8$),  if $\gamma_k^s(T)=\frac{3kn}{8}$, then \cite[Theorem 3.4]{Fahimeh2} shows $T$ is a $\{P_4\}$-branch tree (resp. $\{P_4, P_5\}$-branch tree) with a $k$-PSRDF that simultaneously serves as a $\gamma_k^s(T)$-function and $\gamma_k^{ps}(T)$-function and so we also have $\gamma_k^{ps}(T) = \frac{3kn}{8}$.
\end{remark}

Although the original proof of \cite[Theorem 1]{perfect2} effectively identifies the optimal legion arrangements establishing
Corollary~\ref{tree.even}, the argument is notably lengthy. While our underlying strategy parallels the standard methodology
in~\cite{perfect2}, unifying the various structural cases yields a significantly more concise and transparent exposition.
To facilitate this streamlined proof, we introduce a novel class of auxiliary graphs, which we term \textit{chelicerates}.
This family naturally generalizes several well-known structures, including paths of length smaller than four, stars, healthy and wounded
spiders, and certain double stars.

\begin{figure}[htbp]
\centering
\begin{tikzpicture}
[scale=0.6]
\filldraw[fill=red] (0,0) circle (2pt);
\filldraw[fill=red] (0.8,1.5) circle (2pt);
\filldraw[fill=red] (-0.8,1.5) circle (2pt);
\filldraw[fill=red] (1.2,2) circle (2pt);
\filldraw[fill=red] (0.4,2) circle (2pt);
\filldraw[fill=red] (-1.2,2) circle (2pt);
\filldraw[fill=red] (-0.4,2) circle (2pt);

\filldraw[fill=red] (2,0.5) circle (2pt);
\filldraw[fill=red] (-2,0.5) circle (2pt);
\filldraw[fill=red] (1.8,-0.3) circle (2pt);
\filldraw[fill=red] (-1.8,-0.3) circle (2pt);
\filldraw[fill=red] (1.3,-0.7) circle (2pt);
\filldraw[fill=red] (-1.3,-0.7) circle (2pt);

\filldraw[fill=red] (2.5,0.1) circle (2pt);
\filldraw[fill=red] (-2.5,0.1) circle (2pt);
\filldraw[fill=red] (2.2,-0.8) circle (2pt);
\filldraw[fill=red] (-2.2,-0.8) circle (2pt);
\filldraw[fill=red] (-1.6,-1.3) circle (2pt);

\draw (0,0) -- (0.8,1.5);
\draw (0,0) -- (-0.8,1.5);
\draw (0,0) -- (2,0.5);
\draw (0,0) -- (1.8,-0.3);
\draw (0,0) -- (1.3,-0.7);
\draw (0,0) -- (-2,0.5);
\draw (0,0) -- (-1.8,-0.3);
\draw (0,0) -- (-1.3,-0.7);

\draw (0.8,1.5) -- (1.2,2);
\draw (0.8,1.5) -- (0.4,2);

\draw (-0.8,1.5) -- (-0.4,2);
\draw (-0.8,1.5) -- (-1.2,2);

\draw (2,0.5) -- (2.5,0.1);
\draw (1.8,-0.3) -- (2.2,-0.8);
\draw (-2,0.5) -- (-2.5,0.1);
\draw (-1.8,-0.3) -- (-2.2,-0.8);
\draw (-1.3,-0.7) -- (-1.6,-1.3);
\end{tikzpicture}

 \caption{An example of a chelicerate graph.}
\label{fig1}
\end{figure}
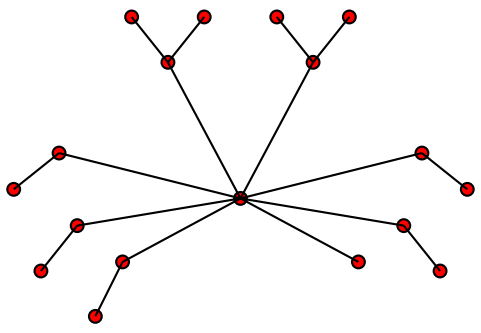

For non-negative integers $a, b, c$ with $a+b+c \geq 1$, a graph $G$ is called a \textit{chelicerate}, denoted by $S_{a,b,c}$, if it is
constructed from a star $K_{1,a+b+c}$ with center $u$ as follows:
\begin{itemize}
    \item $a$ pendant edges incident to $u$ are left unchanged;
    \item $b$ pendant edges are subdivided exactly once;
    \item to the leaf of each of the remaining $c$ pendant edges, two additional pendant edges are attached.
\end{itemize}
The vertex $u$ is designated as the \textit{head} of the chelicerate. The $a$ unchanged pendant edges are called
\textit{wounded feet}, the $b$ subdivided edges are referred to as \textit{healthy feet}, and the $c$ original edges
together with their attached pendant edges are collectively termed \textit{palps}.  The name alludes to the zoological subphylum Chelicerata, whose prosoma carries pincer-like mouthparts and jointed walking 
legs, respectively mirrored by the palps and feet of $S_{a,b,c}$. Since the specialization $c=0$ (and further $b=0$) 
recovers spiders and stars, this inclusion parallels the 
biological one Araneae $\subseteq$ Chelicerata. As an instance, $S_{1,5,2}$ is illustrated in Figure~\ref{fig1}.

We now determine the perfect strong Roman $k$-domination number of a chelicerate.
\begin{proposition}\label{chel}
Let $a,b,c$ be non-negative integers such that $a+b+c \geq 1$ and $(a,b,c)\notin \{(0,1,0), (0,0,1), (1,0,1)\}$. If $G \cong S_{a,b,c}$ is a chelicerate
with $n\geq 3$ vertices, then
 $$\gamma_k^{ps}(G)=\begin{cases}
2k, & \text{if } G \cong S_{0,1,1}; \\[4pt]
\frac{k}{2}+ck,  & \text{if } G \cong S_{0,0,c} \text{ with } c\geq 2; \\[4pt]
k+\frac{bk}{2}+ck, & \text{otherwise}.
\end{cases}$$
Moreover, $\gamma_k^{ps}(S_{0,1,0})=\gamma_k^{ps}(S_{2,0,0})$, $\gamma_k^{ps}(S_{0,0,1})=\gamma_k^{ps}(S_{3,0,0})$, and $\gamma_k^{ps}(S_{1,0,1})=\gamma_k^{ps}(S_{2,1,0})$.
\end{proposition}

\begin{proof}
Let $u$ be the head of $G$. Consider an arbitrary wounded foot, and let $v_w$ denote its leaf adjacent to $u$.
Similarly, for an arbitrary healthy foot, let $v_h$ be the neighbor of $u$ and $v_{h1}$ the leaf adjacent to $v_h$.
For an arbitrary palp, let $v_p$ be the neighbor of $u$, and let $v_{p1}, v_{p2}$ be the two leaves adjacent to $v_p$.
Let $f$ be a $k$-PSRDF of $G$. By Lemma~\ref{even}, we may assume without loss of generality that  $f(v)\in\{0,\frac{k}{2},k\}$ for all $v\in V(G)$, in particular $f(u)\in\{0,\frac{k}{2},k\}$.
We distinguish three cases according to the value of $f(u)$.

\noindent \textbf{Case 1.} $f(u)=0$.

Since $f(u) =0$, the vertex $u$ requires  exactly a total weight of $k$ from its neighbors assigned values strictly greater
than $\frac{k}{2}$. Because all vertex values are restricted to $\{0, \frac{k}{2}, k\}$, the only way to achieve this sum is to assign exactly
one neighbor the value $k$, while all remaining neighbors must be assigned zero or $\frac{k}{2}$.
We evaluate the minimum weight contribution of each foot type under these two scenarios (acting as the defender, or not):

\begin{itemize}
    \item \textit{Wounded foot:} If it defends $u$, then $f(v_w)=k$, contributing $k$. Otherwise, $f(v_w)=\frac{k}{2}$,
    contributing $\frac{k}{2}$. The marginal cost of defending is $\frac{k}{2}$.
    \item \textit{Healthy foot:} If it defends $u$, we set $f(v_h)=k$ and $f(v_{h1})=0$, contributing $k$.
    Otherwise, we set $f(v_h)=f(v_{h1})=\frac{k}{2}$ or $f(v_h)=0, f(v_{h1})=k$, also contributing $k$. The marginal cost of defending is $0$.
    \item \textit{Palp:} If it defends $u$, we set $f(v_p)=k$ and $f(v_{p1})=f(v_{p2})=0$, contributing $k$.
    Otherwise, we set $f(v_p)=f(v_{p1})=f(v_{p2})=\frac{k}{2}$  or $f(v_p)=0$, $f(v_{p1})=k$, $f(v_{p2})=\frac{k}{2}$, contributing $\frac{3k}{2}$. The marginal cost of defending is $-\frac{k}{2}$.
\end{itemize}
To minimize $\omega(f)$, we select the foot type that incurs the smallest marginal cost. Consequently, the minimum weight in this case is
 $$ L_{a,b,c} = \begin{cases}
\frac{(a+1)k}{2}, & \text{if } b=c=0; \\
\frac{ak}{2} + bk, & \text{if } c=0 \text{ and } b \geq 1; \\
\frac{ak}{2} + bk + \frac{(3c-1)k}{2}, & \text{if } c \geq 1.
\end{cases} $$

\noindent \textbf{Case 2.} $f(u)=\frac{k}{2}$.

Because $f(u) \geq \frac{k}{2}$, the vertex $u$ does not require defense, placing no restrictions on the values of its neighbors
other than the internal $k$-PSRDF constraints of their respective subgraphs. The minimum weight contributions are as follows:
a wounded foot contributes $\frac{k}{2}$ (by setting $f(v_w)=\frac{k}{2}$); a healthy foot contributes $k$ (by setting either $f(v_h)=k$, $f(v_{h1})=0$ or $f(v_h)=0$, $f(v_{h1})=k$ or $f(v_h)=f(v_{h1})=\frac{k}{2}$); and a palp contributes $k$ (by setting $f(v_p)=k$, $f(v_{p1})=f(v_{p2})=0$). Summing these yields
 $$ \omega(f)\geq L'_{a,b,c} = \frac{k}{2} + \frac{ak}{2} + bk + ck. $$

\noindent \textbf{Case 3.} $f(u)=k$.

Here, $u$ does not require defense; moreover, its value of $k$ can be utilized to defend its neighbors, thereby reducing their required
weights. The minimum weight contributions are: a wounded foot contributes $0$ (by setting $f(v_w)=0$);
a healthy foot contributes $\frac{k}{2}$ (by setting $f(v_h)=0$, $f(v_{h1})=\frac{k}{2}$);
and a palp contributes $k$ (by setting either $f(v_p)=0$, $f(v_{p1})=f(v_{p2})=\frac{k}{2}$ or $f(v_p)=k$, $f(v_{p1})=f(v_{p2})=0$). Summing these yields
 $$ \omega(f)\geq L''_{a,b,c} = k + \frac{bk}{2} + ck. $$
A direct comparison of $L_{a,b,c}$, $L'_{a,b,c}$, and $L''_{a,b,c}$ establishes the global minimum:
\begin{itemize}
    \item If $b=c=0$, then $L''_{a,b,c} < L_{a,b,c} = L'_{a,b,c}$, yielding a minimum of $k$.
    \item If $c=0$ and $b \geq 1$, we observe that $L''_{a,b,c}\leq L_{a,b,c} < L'_{a,b,c}$ since $(a,b,c) \neq (0,1,0)$.
    \item If $c =1$, we have $L_{a,b,c} < L'_{a,b,c}$. Comparing $L_{a,b,c}$ and $L''_{a,b,c}$ reveals that $L_{a,b,c} < L''_{a,b,c}$ if and only if $a+b < 2$.
    The only triples satisfying $c=1$ and $a+b < 2$ are $(0,0,1)$, $(1,0,1)$, and $(0,1,1)$; the first two are excluded by hypothesis.
    For $(0,1,1)$, the minimum is $L_{0,1,1} = 2k$. For all remaining triples with $c=1$ and $a+b \geq 2$, the minimum is $L''_{a,b,c}$.
    \item If $c\geq 2$, then $L'_{a,b,c} \leq L_{a,b,c}$. Moreover,  $L'_{a,b,c} < L''_{a,b,c}$ if and only if $a+b =0$.   
\end{itemize}

To show that these bounds are tight, we construct $k$-PSRDFs $g_{\scriptscriptstyle G}$ for each structural case.
\begin{itemize}
    \item \textit{For $G \cong S_{0,1,1}$:} Define $g_{\scriptscriptstyle G}(v_p)=g_{\scriptscriptstyle G}(v_{h1})=k$, and
    $g_{\scriptscriptstyle G}(v)=0$ for other vertices $v$. 
    This realizes Case~1, achieving $\omega(g_{\scriptscriptstyle G}) = 2k$.
    \item \textit{For $G \cong S_{0,0,c}$ with $c \geq 2$:} Define $g_{\scriptscriptstyle G}(u)=\frac{k}{2}$, $g_{\scriptscriptstyle G}(v_p)=k$, and
    $g_{\scriptscriptstyle G}(v_{p1})=g_{\scriptscriptstyle G}(v_{p2})=0$ for all palps. This realizes Case~2,
    achieving $\omega(g_{\scriptscriptstyle G}) = \frac{k}{2} + ck$.
    \item \textit{Otherwise:} Define $g_{\scriptscriptstyle G}(u)=k$,  $g_{\scriptscriptstyle G}(v_w)=g_{\scriptscriptstyle G}(v_h)=g_{\scriptscriptstyle G}(v_p)=0$, $g_{\scriptscriptstyle G}(v_{h1})=g_{\scriptscriptstyle G}(v_{p1})=g_{\scriptscriptstyle G}(v_{p2})=\frac{k}{2}$.       This realizes Case~3, achieving $\omega(g_{\scriptscriptstyle G}) = k + \frac{bk}{2} + ck$.
\end{itemize}
In each scenario, one readily verifies that $g_{\scriptscriptstyle G}$ satisfies the defining conditions of a $k$-PSRDF,
thereby establishing equality. The final assertions follow directly from the graph isomorphisms
 $S_{0,1,0} \cong S_{2,0,0}$, $S_{0,0,1} \cong S_{3,0,0}$, and $S_{1,0,1} \cong S_{2,1,0}$.
\end{proof}

\begin{remark}\label{remark2}
Let $G \cong S_{a,b,c}$ be a chelicerate with $n \geq 3$ vertices. Using the identity $n=1+a+2b+3c$ and the values
of $\gamma_k^{ps}(S_{a,b,c})$ established in Proposition~\ref{chel}, a straightforward computation shows that
 $\gamma_k^{ps}(S_{0,1,1})= \frac{2kn}{5} - \frac{2k}{5}$; $\gamma_k^{ps}(S_{0,0,c})= \frac{2kn}{5} - \frac{k(2c-1)}{10} \leq \frac{2kn}{5} -
 \frac{3k}{10}$ for any $c \geq 2$; $\gamma_k^{ps}(S_{0,1,0})= \frac{2kn}{5} - \frac{k}{5}$; $\gamma_k^{ps}(S_{0,0,1})= \frac{2kn}{5} - \frac{3k}{5}$; $\gamma_k^{ps}(S_{1,0,1})= \frac{2kn}{5} - \frac{k}{2}$;   and for all other valid parameters, $\gamma_k^{ps}(G)= \frac{2kn}{5} - \frac{k(4a+3b+2c-6)}{10}
 \leq \frac{2kn}{5}$. Furthermore, the equality $\gamma_k^{ps}(G) = \frac{2kn}{5}$ holds if and only if $G \cong S_{0,2,0}$.
In particular, if $G\in \{S_{0,1,1}, S_{0,2,2}, S_{0,3,0}, S_{1,2,0}\}$, then $\gamma_k^{ps}(G)\leq \frac{2kn}{5}-\frac{3k}{10}$; and if $G\cong S_{r,0,0}$ for some $r\geq 2$, then $\gamma_k^{ps}(G)\leq \frac{2kn}{5} - \frac{k}{5}$.
\end{remark}

Henceforth in this section, for any chelicerate $T$ with $n \geq 3$ vertices, let $g_{\scriptscriptstyle T}$ denote the optimal
 $k$-PSRDF constructed in the proof of Proposition~\ref{chel}. We now present the promised direct,
 streamlined proof of Corollary~\ref{tree.even}.

\begin{proof}[Direct Proof of Corollary~\ref{tree.even}]
We proceed by induction on $n$  and use $|H|$ for the order of any graph $H$ for our convenience. By  Remark~\ref{remark2}, the result holds for chelicerates; hence, we assume $T$ is a graph of order $n\geq 6$ which is not a chelicerate and that the assertion holds for every tree of order less than $n$.   Let  $P= v_1 \dots v_{d+1}$ be a diametral path in $T$, where $d = \operatorname{diam}(T)$. Root $T$ at $v_1$ and choose $P$ such that $\deg_T(v_d)$ is maximized.

Throughout the proof, for any considered subtree $T'$ (resp. $T''$),  let $f'$ (resp. $f''$) denote a $\gamma_k^{ps}(T')$-function (resp. $\gamma_k^{ps}(T'')$-function) which, by Lemma~\ref{even}, can be chosen to satisfy $f'(v) \in \{0, \frac{k}{2}, k\}$ for all $v \in V(T')$ (resp. $f''(v) \in \{0, \frac{k}{2}, k\}$ for all $v \in V(T'')$). We construct a $k$-PSRDF $f$ on $T$ of weight at most $\frac{2kn}{5}$ by considering the following two cases, distinguished by the degree of $v_d$.

\noindent \textbf{Case 1.} $\deg_T(v_d) \geq 4$. 

In this case, $T_{v_d}  \cong S_{a,0,0}$ with head $v_d$ for some integer $a \geq 3$. Let $T' = T \setminus T_{v_d}$. Since $T$ is not a chelicerate, we have $|T'| \geq 3$. Define $f$ by
setting $f = g_{\scriptscriptstyle S_{a,0,0}}$ on $T_{v_d}$ and $f = f'$ on $T'$, with the adjustment that if $f'(v_{d-1}) =0$, we set
$f(v_{d-1}) = \frac{k}{2}$. It follows that $f$ is a $k$-PSRDF on $T$ with weight at most $\omega(f')+\frac{3k}{2}$. Thus, by the inductive hypothesis and the fact that $|T_{v_d}|= \deg_T(v_d)\geq 4$ we obtain
$$ \omega(f) \leq \omega(f') + \frac{3k}{2} \leq \frac{2k(n-|T_{v_d}|)}{5} + \frac{3k}{2} \leq \frac{2k(n-4)}{5} + \frac{3k}{2} < \frac{2kn}{5}.$$

\noindent \textbf{Case 2.} $\deg_T(v_d) \leq 3$. 

Here, $T_{v_{d-1}} \cong S_{a,b,c}$ with head $v_{d-1}$ for some non-negative integers $a, b, c$ such that $b + c \geq 1$. If $c \geq 3$, let $T'$ be the tree obtained from $T$ by removing all palps of $T_{v_{d-1}}$. Note that $|T'| = n - 3c \geq 3$. Define $f = f'$ on $T'$, $f(v) = k$ for each child $v$ of $v_{d-1}$
with $\deg_T(v) = 3$ and $f(v) = 0$ for other vertices $v$ in $T$.
Furthermore, if $f'(v_{d-1}) =0$, we modify $f$ by setting $f(v_{d-1}) = \frac{k}{2}$.
It is straightforward to verify that $f$ is a $k$-PSRDF on $T$. Thus, by the inductive hypothesis and the condition $c \geq 3$, we deduce
$$ \omega(f) \leq \omega(f') + ck + \frac{k}{2} \leq \frac{2k(n - 3c)}{5} + ck + \frac{k}{2} < \frac{2kn}{5}. $$

Suppose now that $c \leq 2$. Let $T' = T \setminus T_{v_{d-1}}$. Since $T$ is a non-chelicerate tree, $T'$ is a tree satisfying $|V(T')| \geq 3$.
Now consider the following subcases, based on the structure of $T_{v_{d-1}}$ and the value of $f'(v_{d-2})$.

\noindent \textbf{Subcase 2.1.} $f'(v_{d-2})\geq \frac{k}{2}$ and $ T_{v_{d-1}}\not\cong S_{0,1,1}$.

Define $f$ such that $f=f'$ on $T'$ and $f=g_{\scriptscriptstyle T_{v_{d-1}}}$ on $T_{v_{d-1}}$ with the adjustment that  if $f'(v_{d-2})=k$ and $T_{v_{d-1}}\in \{S_{0,0,1},S_{1,0,1}\}$, modify $f$ by changing $f(v_{d-1})$
from zero to $\frac{k}{2}$; if $f'(v_{d-2})=k$ and $T_{v_{d-1}} \cong  S_{0,1,0}$, modify $f$ by swapping the values of $f(v_d)$
and $f(v_{d+1})$. Then, by the inductive hypothesis, the fact that $n=|T_{v_{d-1}}|+|T'|$, and Remark~\ref{remark2}, we have
\begin{equation}\label{eq1}
\omega(f)\leq \omega(f')+\omega(g_{\scriptscriptstyle T_{v_{d-1}}})+\frac{k}{2}\leq \frac{2k|T'|}{5}+(\frac{2k|T_{v_{d-1}}|}{5}-\frac{k}{2})+\frac{k}{2}=\frac{2kn}{5},
\end{equation}
when $T_{v_{d-1}}\in \{S_{0,0,1},S_{1,0,1}\}$. Otherwise, we have
\begin{equation}\label{eq2}
\omega(f)=\omega(f')+\omega(g_{\scriptscriptstyle T_{v_{d-1}}})\leq \frac{2k|T'|}{5}+\frac{2k|T_{v_{d-1}}|}{5}=\frac{2kn}{5}.
\end{equation}
Note that if $T'$ is a $\{P_5\}$-branch tree, then by Corollary \ref{lemma1}, we may assume $f'(v_{d-2})\leq \frac{k}{2}$.
This implies that the first two equalities in \ref{eq1} do not occur simultaneously. Moreover the equality holds in \ref{eq2}
if and only if equality holds for both $T'$ and $T_{v_{d-1}}$. Therefore, by the inductive hypothesis and
Remark \ref{remark2}, $T'$ is a $\{P_5\}$-branch tree and $T_{v_{d-1}}\cong S_{0,2,0}$. In this case, define $f=g_{\scriptscriptstyle S_{0,2,0}}$ on $T_{v_{d-1}}$. Furthermore, using the notation
from Corollary \ref{lemma1}, if $v_{d-2}=x_1$
in a branch of $T'$, define $f=f^*$ on each branch of $T'$; otherwise, if $v_{d-2}=x_2$, define $f=f^{**}$ on each
branch of $T'$. Next, change $f(v_{d-2})$ from $\frac{k}{2}$ to zero. Then $f$ is a $k$-PSRDF on $T$ with weight less than $\frac{2kn}{5}$.
This shows that the only case in which equality holds is when $v_{d-2}=x_3$ and so  $T$ is a $\{P_5\}$-branch tree.

\noindent \textbf{Subcase 2.2.} $f'(v_{d-2})=0$ and $T_{v_{d-1}}\notin \{S_{0,2,2}, S_{0,3,0}, S_{1,2,0}\}$.

Define $f=f'$ on $T'$ and extend $f'$ to a $k$-PSRDF on $T$ by considering the following cases according to the values of $a$, $b$ and $c$.

\noindent \textbf{2.2.1.} $1+a+2b<2c$.

Define $f(v_{d-1}) = \frac{k}{2}$, $f(v) = \frac{k}{2}$ for each leaf neighbor $v$ of $v_{d-1}$, $f(v) = k$
for every non-leaf neighbor $v$ of $v_{d-1}$ in $T_{v_{d-1}}$, $f(v) = 0$ for all remaining vertices $v$ in $T_{v_{d-1}}$. Then the inductive hypothesis yields
 $$\omega(f) = \omega(f') + \frac{k}{2} + \frac{ak}{2} + bk + ck \leq \frac{2k(n - 1 - a - 2b - 3c)}{5} + \frac{k(1 + a + 2b + 2c)}{2} < \frac{2kn}{5}.$$

\noindent \textbf{2.2.2.} $a+2b< 4+2c$, $c\leq 1$.

Define $f(v_{d-1}) = 0$, $f(v_d) = k$, $f(v) = 0$ for every child $v$ of $v_d$, and $f(v) = \frac{k}{2}$  for other vertices $v$ in $T_{v_{d-1}}$. Then by the inductive hypothesis we have
 $$\omega(f) = \omega(f') + \frac{ak}{2} + bk + ck \leq \frac{2k(n - 1 - a - 2b - 3c)}{5} + \frac{k(a + 2b + 2c)}{2} < \frac{2kn}{5}.$$

\noindent \textbf{2.2.3.} $(a,b,c)=(0,2,0)$.

Let $f$ be defined by $f = f^{**}$ on $T_{v_{d-1}}$  (as in Corollary~\ref{lemma1}).
Then by inductive hypothesis
 $$\omega(f) = \omega(f') + \omega(f^{**}) \leq \frac{2k|T'|}{5} + 2k = \frac{2kn}{5}.$$
Equality holds if and only if $\omega(f') = \frac{2k|T'|}{5}$. By the inductive hypothesis, this implies $T'$ is a $\{P_5\}$-branch graph.
Consequently, by an argument analogous to Subcase~2.1, equality holds precisely when $T$ is a $\{P_5\}$-branch tree.

\noindent \textbf{2.2.4.}  The remaining configurations of $a,b,c$.

Define $f = g_{\scriptscriptstyle T_{v_{d-1}}}$ on $T_{v_{d-1}}$.
Upon updating $f(v_{d-2})$ to $\frac{k}{2}$, the function $f$ becomes a $k$-PSRDF on $T$.
By the inductive hypothesis, $n=|T'|+|T_{v_{d-1}}|$, Remark~\ref{remark2}, and the conditions on $a, b, c$, we deduce
 $$\omega(f) = \omega(f') + \omega(g_{\scriptscriptstyle T_{v_{d-1}}}) + \frac{k}{2} \leq \frac{2k|T'|}{5} + (\frac{2k|T_{v_{d-1}}|}{5} -
 \frac{k(4a+3b+2c-6)}{10} )+ \frac{k}{2} \leq \frac{2kn}{5}.$$
 Equality requires $\omega(f') = \frac{2k|T'|}{5}$ and $T_{v_{d-1}} \in \{S_{0,3,1}, S_{1,1,2}, S_{2,1,0}\}$. By the inductive hypothesis $T'$ is a $\{P_5\}$-branch graph. In this scenario, by redefining $f$ on $T'$ using Corollary~\ref{lemma1}, we may assume $f'(v_{d-2})\geq \frac{k}{2}$ and so by Subcase 2.1, we obtain a $k$-PSRDF of weight strictly less than $\frac{2kn}{5}$.

\noindent \textbf{Subcase 2.3.} For all choices of $v_{d-1}, T_{v_{d-1}}\in \mathcal{S}= \{S_{0,1,1},S_{0,2,2}, S_{0,3,0}, S_{1,2,0}\}$.

Let $\mathcal{C}$ be the set of all children of $v_{d-2}$ and $s_i$ be the number of degree-$i$ children of $v_{d-2}$ all of whose children, if any, are leaves. We proceed by considering the following subcases in terms of the values of $s_i$ and the form of $T_{v_{d-1}}$ for different choices of $v_{d-1}$.

\noindent \textbf{2.3.1.} There exists $u\in \mathcal{C}$ (distinct from $v_{d-1}$) with $T_u\in \mathcal{S}\cup \{S_{r,0,0} \mid r\geq 2\}$ such that $T_u$ and $T_{v_{d-1}}$ are not simultaneously isomorphic to $S_{0,1,1}$. 

Suppose $T''=T\setminus (T_u\cup T_{v_{d-1}})$. Then $|T''|\geq 3$, since $\diam (T)\geq 5$. Define $f=g_{\scriptscriptstyle T_u}$ on $T_u$, $f=g_{\scriptscriptstyle T_{v_{d-1}}}$ on $T_{v_{d-1}}$ and $f=f''$ on $T''$.  Also if $f(v_{d-2})=0$, change $f(v_{d-2})$ to $\frac{k}{2}$ and if $T_u$ or $T_{v_{d-1}}$ is isomorphic to $S_{0,1,1}$ and $f(v_{d-2})=k$, change the value assigned to head of $S_{0,1,1}$ from zero to $\frac{k}{2}$. Thus $f$ is a $k$-PSRDF on $T$ and so inductive hypothesis, $n=|T''|+|T_u|+|T_{v_{d-1}}|$ and Remark~\ref{remark2} imply
\begin{align}\label{eq3}
\nonumber \omega (f)&\leq \omega (f'')+\omega (g_{\scriptscriptstyle T_u})+\omega (g_{\scriptscriptstyle T_{v_{d-1}}})+\frac{k}{2}\\
&\leq \frac{2k|T''|}{5}+(\frac{2k|T_u|}{5}-\frac{k}{5})+(\frac{2k|T_{v_{d-1}}|}{5}-\frac{3k}{10})+\frac{k}{2}=\frac{2kn}{5}.
\end{align}
 If the second equality in \ref{eq3} holds, then $T_u\cong S_{2,0,0}$, $T_{v_{d-1}}\cong S_{0,3,0}$ and by inductive hypothesis $T''$ is a $\{P_5\}$-branch graph. So by Corollary~\ref{lemma1} we may choose $f''$ such that $f''(v_{d-2})\geq \frac{k}{2}$. Hence the first inequality in \ref{eq3} is strict.  Thus the equality can not occur in this case.

\noindent \textbf{2.3.2.}  $\sum_{i\geq 3} s_i=0$ and for all choices of $v_{d-1}$, $T_{v_{d-1}}\cong S_{0,1,1}$.

We proceed by considering the value of $s_1+s_2$.

\noindent \textbf{a.} $s_1+s_2=0$.

Suppose $T''=T\setminus \bigcup_{u \in \mathcal{C}} T_u$. Since $T$ is not a chelicerate,  $|T''|\geq 3$. If $f''(v_{d-2})=k$, then the minimality of $\omega (f'')$ implies $f''(v_{d-3})=0$. By redefining $f''(v_{d-2})=f''(v_{d-3})=\frac{k}{2}$, we may assume without loss of generality that $f''(v_{d-2})\leq \frac{k}{2}$. Define $f=g_{\scriptscriptstyle S_{0,1,1}}$ on $T_u$ for each $u\in \mathcal{C}$ and $f=f''$ on $T''$. Hence $f$ is a $k$-PSRDF on $T$ and so by inductive hypothesis, $n=|T''|+\sum_{u \in \mathcal{C}} |T_u|$ and Remark~\ref{remark2} we have
$$\omega (f)=\omega (f'')+\sum_{u \in \mathcal{C}}\omega (g_{\scriptscriptstyle T_u})\leq \frac{2k|T''|}{5}+\sum_{u \in \mathcal{C}}(\frac{2k|T_u|}{5}-\frac{2k}{5})<\frac{2kn}{5}.$$

\noindent \textbf{b.}   $s_1+s_2\geq 1$.

Suppose $u\in \mathcal{C}$ with $1\leq \deg_T(u)\leq 2$, $T''=T\setminus (T_{v_{d-1}}\cup T_u)$. Since $T''$ is not a chelicerate, $|T''|\geq 3$. Define $f=f''$ on $T''$, $f=g_{\scriptscriptstyle S_{0,1,1}}$ on $T_{v_{d-1}}$ and $f(v)=\frac{k}{2}$ for vertices $v$ in $T_u$. Also if $f''(v_{d-2})=k$, interchange the values of $f(u)$ and $f(v_{d-1})$. Thus $f$ defines a $k$-PSRDF on $T$ and so by inductive hypothesis, $n=|T''|+|T_{v_{d-1}}|+|T_u|$, $|T_u|\leq 2$ and Remark~\ref{remark2} we have
$$\omega (f)=\omega (f'')+\omega (g_{\scriptscriptstyle T_{v_{d-1}}})+\frac{k|T_u|}{2}\leq \frac{2k|T''|}{5}+(\frac{2k|T_{v_{d-1}}|}{5}-\frac{2k}{5})+\frac{k|T_u|}{2}=\frac{2kn}{5}-\frac{k(4-|T_u|)}{10} <\frac{2kn}{5}.$$

\noindent \textbf{2.3.3.} $\sum_{i\geq 3} s_i=0$, $v_{d-1}$ is the only child of $v_{d-2}$ with non-leaf children and $T_{v_{d-1}}\in\{S_{0,2,2}, S_{0,3,0}, S_{1,2,0}\}$. 

We proceed by considering the value of $s_1+s_2$.

\noindent \textbf{a$^\prime$.} $s_1+s_2=0$.

Then  $\deg_T(v_{d-2})=2$. Suppose $T''=T\setminus T_{v_{d-2}}$. Define $f=g_{\scriptscriptstyle T_{v_{d-1}}}$ on $T_{v_{d-1}}$. Also if $|T''|=2$, define $f(v_1)=f(v_2)=\frac{k}{2}, f(v_3)=0$. Otherwise define $f=f''$ on $T''$,  and $f(v_{d-2})=\frac{k}{2}$. Hence $f$ is a $k$-PSRDF on $T$ and so inductive hypothesis, $n=|T''|+|T_{v_{d-1}}|+1$ and Remark~\ref{remark2} imply
$$\omega (f)=\omega (g_{\scriptscriptstyle T_{v_{d-1}}})+k\leq (\frac{2k|T_{v_{d-1}}|}{5}-\frac{3k}{10})+k <\frac{2kn}{5},$$
when $|T''|=2$ and
$$\omega (f)= \omega (f'')+\omega (g_{\scriptscriptstyle T_{v_{d-1}}})+\frac{k}{2}\leq \frac{2k|T''|}{5}+(\frac{2k|T_{v_{d-1}}|}{5}-\frac{3k}{10})+\frac{k}{2} <\frac{2kn}{5},$$
when $|T''|\geq 3$.

\noindent \textbf{b$^\prime$.} $s_1+s_2=1$.

Suppose $T''=T\setminus T_{v_{d-2}}$. If $|T''|= 2$, then $T\setminus T_{v_{d-1}}$ is the chelicerate $S_{s_1, 1+s_2,0}$ with head $v_{d-2}$. So defining $f=g_{\scriptscriptstyle T_{v_{d-1}}}$ on $T_{v_{d-1}}$ and $f=g_{\scriptscriptstyle  S_{s_1, 1+s_2,0}}$ on $T\setminus T_{v_{d-1}}$ in conjunction with Remark~\ref{remark2} obtains a $k$-PSRDF $f$ with weight less than $\frac{2kn}{5}$. Otherwise, if $|T''|\geq 3$, define $f=g_{\scriptscriptstyle T_{v_{d-1}}}$ on $T_{v_{d-1}}$, $f=f''$ on $T''$ and $f(v)=\frac{k}{2}$ for other vertices $v$ in $T$. Thus $f$ is a $k$-PSRDF on $T$ and so inductive hypothesis, $n=|T''|+|T_{v_{d-1}}|+1+s_1+2s_2$, $s_1+s_2=1$ and Remark~\ref{remark2} imply
\begin{align*}
\omega (f)&=\omega (f'')+\omega (g_{\scriptscriptstyle T_{v_{d-1}}})+\frac{k(1+s_1+2s_2)}{2}\\
&\leq \frac{2k|T''|}{5}+(\frac{2k|T_{v_{d-1}}|}{5}-\frac{3k}{10})+\frac{k(1+s_1+2s_2)}{2}\\
&=\frac{2kn}{5}-\frac{k(2-s_1-2s_2)}{10}\leq \frac{2kn}{5}.
 \end{align*}
If the equality holds, by inductive hypothesis, $T''$ is a $\{P_5\}$-branch graph and so by Corollary~\ref{lemma1} we can choose $f''$ so that $f''(v_{d-3})\leq \frac{k}{2}$. Hence one can reduce the value of $f(v_{d-2})$  to zero to get a $k$-PSRDF with weight less than $\omega (f'')+\omega (g_{\scriptscriptstyle T_{v_{d-1}}})+\frac{(1+s_1+2s_2)k}{2}$. So the equality does not hold in this case.

\noindent \textbf{c$^\prime$.} $s_1+s_2\geq 2$.

In view of Subcase 2.1, we may assume $f'(v_{d-2})=0$. If $f'(v_{d-3})\geq \frac{k}{2}$, since $s_1+s_2\geq 2$ and $f'$ is a $\gamma_k^{ps}(T')$-function, by reassigning $v_{d-2}$ and its descendants in $T'$ we get to a $\gamma_k^{ps}(T')$-function $g'$ on $T'$ with $g'(v_{d-2})=k$ and so the result follows from Subcase 2.1. Otherwise we may assume for every $\gamma_k^{ps}(T')$-function $f'$, $f'(v_{d-2})=f'(v_{d-3})=0$. Define $f =g_{\scriptscriptstyle T_{v_{d-1}}}$ on $T_{v_{d-1}}$, $f(v)=\frac{k}{2}$ for all descendants $v$ of $v_{d-2}$ in $T'$ and $f(v)=f'(v)$ for other vertices $v$ in $T'$. Therefore $f$ defines a $k$-PSRDF on $T$ and so by the inductive hypothesis, $n=|T'|+|T_{v_{d-1}}|$ and Remark~\ref{remark2}
\begin{equation*}
\omega (f)=\omega (f')+\omega (g_{\scriptscriptstyle T_{v_{d-1}}})\leq \frac{2k|T'|}{5}+(\frac{2k|T_{v_{d-1}}|}{5}-\frac{3k}{10}) <\frac{2kn}{5}.
\end{equation*}
\end{proof}

\section{Perfect strong Roman $k$-domination for odd integers $k$}
In this section, we investigate odd integers $k \ge 3$, establishing analogues to the results presented in  Section~3.
We begin with the odd counterpart to Lemma~\ref{even}.

\begin{lemma}\label{odd}
For any $\gamma_k^{ps}(G)$-function $f = (V_0, \dots, V_k)$, there exists an optimal $k$-PSRDF $f'=(V'_0, \dots , V'_k)$ such that $V(G) = V'_0 \cup V'_{\frac{k-1}{2}} \cup V'_{\frac{k+1}{2}} \cup V'_k$.
\end{lemma}
\begin{proof}
Let $f$ be a $\gamma_k^{ps}(G)$-function. Suppose there exists a vertex $u \in V(G)$ with $1 \leq f(u) < \frac{k-1}{2}$. By Remark~\ref{Remark1}, $u$ has a unique neighbor $v_u$ with $f(v_u) \ge \frac{k+1}{2}$. Similarly, for any vertex $u' \in N_G(v_u)$ with $1\leq  f(u') \le \frac{k-1}{2}$, $v_u$ is the unique neighbor of $u'$ with value at least $\frac{k+1}{2}$. Furthermore, since $1 \leq f(u) < \frac{k-1}{2}$ and $f(u) + f(v_u) \in \{k, k+1\}$, it follows that $f(v_u) \ge k - f(u) \ge \frac{k+3}{2}$. If there exists a neighbor $w \in N_G(v_u)$ with $f(w) = 0$, then by Remark~\ref{Remark1}, $f(v_u) = k$.

We now construct a modified function $g: V(G) \to \{0, \dots, k\}$. Set $g(v_u) = k$ and $g(u')=0$ for
all $u' \in N_G(v_u)$ with $1 \leq f(u') \leq \frac{k-1}{2}$. For all remaining vertices
$v \in V(G)$, let $g(v) = f(v)$. This local alteration preserves the $k$-PSRDF property without increasing the total weight;
thus, $\omega(g) \leq \omega(f)$.
By iteratively
applying this transformation to any vertex assigned a value strictly between $0$ and $\frac{k-1}{2}$,
we obtain a $\gamma_k^{ps}(G)$-function $f'=(V'_0, \dots , V'_k)$ with $V'_1 = \dots = V'_{\frac{k-3}{2}} = \emptyset$.

Finally, we show that no vertex can be assigned a value strictly between $\frac{k+1}{2}$ and $k$ by $f'$. Suppose, for the sake of contradiction,
that $\frac{k+1}{2} < f'(y) < k$ for some $y\in V(G)$.
Because $f'$ is an optimal function, there must
exist a neighbor $x \in N_G(y)$ such that $f'(x) \leq \frac{k-1}{2}$ (otherwise, reducing the value of $f'(y)$ to $\frac{k+1}{2}$ would yield a
lighter valid function).
Since $V'_1 = \dots = V'_{\frac{k-3}{2}} = \emptyset$, we have $f'(x) \in \{0, \frac{k-1}{2}\}$. So by Remark~\ref{Remark1} and the inequality $\frac{k+1}{2} < f'(y) < k$, we must have $f'(x) = \frac{k-1}{2}$ and $f'(y) = \frac{k+3}{2}$, where $y$ is the unique neighbor of $x$ with value at least $\frac{k+1}{2}$.
Now, define $f''$ by setting $f''(y) = k$, $f''(x) = 0$ for every such neighbor $x$.
For all remaining vertices
$v \in V(G)$, let $f''(v) = f'(v)$.
Then $f''$ is a $k$-PSRDF with $\omega(f'') < \omega(f')$ (as $\frac{k+3}{2} + \frac{k-1}{2} = k+1 > k$), contradicting the optimality of $f'$.
Consequently, $V'_i = \emptyset$ for all $\frac{k+1}{2} < i < k$, and thus $V(G) = V'_0 \cup V'_{\frac{k-1}{2}} \cup V'_{\frac{k+1}{2}} \cup V'_k$,
completing the proof.
\end{proof}

\begin{theorem}\label{perfect strong.odd}
 $$ 0 \leq \gamma_k^{ps}(G) - \frac{k+1}{4} \gamma_3^{ps}(G) \leq \frac{k-3}{4}\min\{n, \gamma_3^{ps}(G)\},$$ and consequently,
 $$ \frac{k+1}{4} \gamma_3^{ps}(G) \leq \gamma_k^{ps}(G) \leq \frac{k-1}{2} \gamma_3^{ps}(G).$$
\end{theorem}
\begin{proof}
Let $f=(V_0, \dots , V_k)$ be a $\gamma_k^{ps}(G)$-function. By Lemma~\ref{odd}, we may assume
without loss of generality that $V_j = \emptyset$ for all $j \notin \{0, \frac{k-1}{2}, \frac{k+1}{2}, k\}$.
Define a function $f'$ by the partition $(V'_0, V'_1, V'_2, V'_3)$, where $V'_0=V_0$, $V'_1=V_{\frac{k-1}{2}}$, $V'_2=V_{\frac{k+1}{2}}$, and
$V'_3=V_k$.
Since the defining constraints for odd $k$ naturally scale down to the $k=3$ case, $f'$ is a $3$-PSRDF. Consequently,
\begin{align*}
  \gamma_k^{ps}(G) = \omega(f) &= \sum_{j=0}^k j|V_j| \\
  &= \frac{k-1}{2}\left|V_{\frac{k-1}{2}}\right| + \frac{k+1}{2}\left|V_{\frac{k+1}{2}}\right| + k|V_k| \\
  &= \frac{k-1}{2}|V'_1| + \frac{k+1}{2}|V'_2| + k|V'_3| \\
  &= \frac{k+1}{4}\left(|V'_1| + 2|V'_2| + 3|V'_3|\right) + \frac{k-3}{4}(|V'_1| + |V'_3|) \\
  &= \frac{k+1}{4}\omega(f') + \frac{k-3}{4}(|V'_1| + |V'_3|) \\
  &\geq \frac{k+1}{4} \gamma_3^{ps}(G),
\end{align*}
where the final inequality holds because $k \geq 3$ and $|V'_1|+|V'_3| \geq 0$.

Conversely, let $g=(V_0, V_1, V_2, V_3)$ be a $\gamma_3^{ps}(G)$-function.
Define a function $g' $ by the partition $(V'_0, \dots , V'_k)$, where $V'_0=V_0$, $V'_{\frac{k-1}{2}}=V_1$, $V'_{\frac{k+1}{2}}=V_2$, $V'_k=V_3$, and $V'_i=\emptyset$ for all other integers $i$.
By an analogous scaling argument, $g'$ is a $k$-PSRDF. Hence,
\begin{align*}
  \gamma_k^{ps}(G) \leq \omega(g') &= \sum_{i=0}^k i|V'_i| \\
  &= \frac{k-1}{2}\left|V'_{\frac{k-1}{2}}\right| + \frac{k+1}{2}\left|V'_{\frac{k+1}{2}}\right| + k|V'_k| \\
  &= \frac{k-1}{2}|V_1| + \frac{k+1}{2}|V_2| + k|V_3| \\
  &= \frac{k+1}{4}\left(|V_1| + 2|V_2| + 3|V_3|\right) + \frac{k-3}{4}(|V_1| + |V_3|) \\
  &= \frac{k+1}{4}\omega(g) + \frac{k-3}{4}(|V_1| + |V_3|) \\
  &\leq \frac{k+1}{4}\gamma_3^{ps}(G) + \frac{k-3}{4}\min\{n, \gamma_3^{ps}(G)\}.
\end{align*}
\end{proof}

The following upper bound for trees is an immediate consequence of Theorem~\ref{perfect strong.odd} and \cite[Theorem 1]{perfect3}.

\begin{corollary}\label{Corodd}
If $T$ is a tree on $n \geq 3$ vertices, then $\gamma_k^{ps}(T) \leq \frac{9(k-1)n}{14}$.
 \end{corollary}
 We now determine the perfect strong Roman $k$-domination number of chelicerates for odd integers $k\geq 3$.
\begin{proposition}\label{chelodd}
Let $ G \cong S_{a,b,c}$ be a chelicerate with $n\geq 3$ vertices, where $a,b,c$ are non-negative integers and $(a,b,c)\neq  (0,1,0)$. Then
$$
\gamma_k^{ps}(G)=
\begin{cases}
k+bk+(c-1)(k+1), & \text{if } G\in \{S_{0,1,1}\}\cup \{S_{0,0,c} \mid 1\leq c <\frac{k+3}{2}\}; \\
k+bk+ck, & \text{if } a> b+1; \\
\frac{k+1}{2} + \frac{a(k-1)}{2} + \frac{b(k+1)}{2} + ck, & \text{otherwise}.
\end{cases}
$$
Moreover, $\gamma_k^{ps}(S_{0,1,0})=\gamma_k^{ps}(S_{2,0,0})$.
\end{proposition}

\begin{proof}
We adopt the vertex notation established in the proof of Proposition~\ref{chel}. Let $f$ be a $k$-PSRDF of $G$. By Lemma~\ref{odd},  we may assume without loss of generality that  $f(v)\in \{0,\frac{k-1}{2},\frac{k+1}{2},k\}$ for all $v\in V(G)$, in particular $f(u)\in \{0,\frac{k-1}{2},\frac{k+1}{2},k\}$. We partition the analysis into four cases according to the value of $f(u)$.

\noindent \textbf{Case 1.} $f(u)=0$. 

Necessarily, $a\leq 2$. To minimize the weight,  values are assigned as locally as possible.

\begin{itemize}
\item If $a=0$, then for each healthy foot we have $f(v_h)+f(v_{h1})=k$, contributing $bk$ in total. For the palps, the optimum is achieved by setting $f(v_p)=k$ and $f(v_{p1})=f(v_{p2})=0$ on one palp, and $f(v_p)=0$, $f(v_{p1})=f(v_{p2})=\frac{k+1}{2}$ on each of the remaining $c-1$ palps (when $c\geq 1$). This gives a total contribution of $k+(c-1)(k+1)$ from the palps.

\item If $a=1$ and $b=0$, the minimal contribution from the wounded foot is $\frac{k+1}{2}$. For the palps, the optimum is achieved by taking $f(v_p)=\frac{k+1}{2}$, $f(v_{p1})=f(v_{p2})=\frac{k-1}{2}$ on one palp, and $f(v_p)=0$, $f(v_{p1})=f(v_{p2})=\frac{k+1}{2}$ on each of the remaining $c-1$ palps. This gives a total of $2k+(c-1)(k+1)$.

\item If $a=1$ and $b\geq 1$, or if $a=2$, each wounded foot contributes at least $\frac{k+1}{2}$, each healthy foot contributes $k$, and each palp contributes $k+1$ (by setting $f(v_p)=0$, $f(v_{p1})=f(v_{p2})=\frac{k+1}{2}$).
\end{itemize}

Thus,
$$
\omega(f)\geq L_{a,b,c}=
\begin{cases}
bk, & \text{if } a=c=0;\\
k+bk+(c-1)(k+1), & \text{if } a=0,\ c\geq 1; \\
2k+(c-1)(k+1), & \text{if } a=1,\ b=0,\ c\geq 1; \\
\frac{a(k+1)}{2}+bk+c(k+1), & \text{if } a=2 \text{ or } (a=1,\,b\geq 1).
\end{cases}
$$

\noindent \textbf{Case 2.} $f(u)=\frac{k-1}{2}$. 

Then $a\leq 1$.

\begin{itemize}
\item If $a\leq 1$ and $a+b>0$, we set $f(v_w)=\frac{k+1}{2}$ for the wounded foot, if any, $f(v_h)+f(v_{h1})=k$ for each healthy foot, and $f(v_p)=0$, $f(v_{p1})=f(v_{p2})=\frac{k+1}{2}$ for each palp.

\item If $a=b=0$, the optimum on the palps is achieved by setting $f(v_p)=\frac{k+1}{2}$, $f(v_{p1})=f(v_{p2})=\frac{k-1}{2}$ on one palp, and $f(v_p)=0$, $f(v_{p1})=f(v_{p2})=\frac{k+1}{2}$ on each of the remaining $c-1$ palps. This gives $2k-1+(c-1)(k+1)$.
\end{itemize}

Hence,
$$
\omega(f)\geq
\begin{cases}
\frac{k-1}{2} + \frac{a(k+1)}{2} + bk + c(k+1), & \text{if } a \leq 1 \text{ and } a+b > 0; \\
2k-1 + (c-1)(k+1), & \text{if } a=b=0.
\end{cases}
$$

\noindent \textbf{Case 3.} $f(u)=\frac{k+1}{2}$. 

The minimum is attained by setting $f(v_w)=\frac{k-1}{2}$ for each wounded foot, $f(v_h)=0$ and $f(v_{h1})=\frac{k+1}{2}$ for each healthy foot, and $f(v_p)=k$, $f(v_{p1})=f(v_{p2})=0$ for each palp. This yields
$$
\omega(f)\geq L'_{a,b,c}= \frac{k+1}{2} + \frac{a(k-1)}{2} +  \frac{b(k+1)}{2}+ck.
$$

\noindent \textbf{Case 4.} $f(u)=k$. 

The minimum occurs when $f(v_w)=0$ for each wounded foot, $f(v_h)+f(v_{h1})=k$ for each healthy foot, and $f(v_p)=k$, $f(v_{p1})=f(v_{p2})=0$ for each palp, giving
$$
\omega(f)\geq L''_{a,b,c}= k+bk+ck.
$$
We now compare the four lower bounds. Since $ n\geq 3$ and $G \not\cong S_{0,1,0}$, $L'_{a,b,c}$ is at most as large as those bounds from Cases~1 and~2 whenever $a\leq 2$, except precisely when $ G\cong  S_{0,1,1}$ or $G \cong S_{0,0,c}$ for some integer $1\leq c<\frac{k+3}{2}$,  or $G\cong S_{2,0,c}$ for some integer $0\leq c<\frac{k-3}{2}$,  in which $L_{a,b,c}$ is strictly better. Furthermore, $L'_{a,b,c}\leq L''_{a,b,c}$ if and only if $a \leq b+1$,
 and when $G\cong S_{2,0,c}$ for some integer $0\leq c<\frac{k-3}{2}$, we have $L'' _{a,b,c}< L_{a,b,c}$.
Combining these comparisons yields the desired lower bound.

To show that this bound is sharp, we now construct optimal $k$-PSRDFs  $g_G$ on $G$  in terms of the functions $g_{\scriptscriptstyle i,G}$, where $g_{\scriptscriptstyle i,G}$ denotes a minimum-weight $k$-PSRDF on $G$ with $g_{\scriptscriptstyle i,G}(u)=i$, for $i\in \left\{0,\frac{k-1}{2},\frac{k+1}{2},k\right\}$.
\begin{itemize}
\item \textit{ For $ G\cong S_{0,1,1}$ or $ G\cong  S_{0,0,c}$ with $1\leq c<\frac{k+3}{2}$:} Let $g_{\scriptscriptstyle G}=g_{\scriptscriptstyle 0,G}$, where  $g_{\scriptscriptstyle 0,G}(u)=g_{\scriptscriptstyle 0,G}(v_h)=0$, $g_{\scriptscriptstyle 0,G}(v_{h1})=k$, and, on one palp, $g_{\scriptscriptstyle 0,G}(v_p)=k$ and $g_{\scriptscriptstyle 0,G}(v_{p1})=g_{\scriptscriptstyle 0,G}(v_{p2})=0$, while on each of the remaining $c-1$ palps, $g_{\scriptscriptstyle 0,G}(v_p)=0$ and $g_{\scriptscriptstyle 0,G}(v_{p1})=g_{\scriptscriptstyle 0,G}(v_{p2})=\frac{k+1}{2}$. This realizes Case 1  achieving $\omega (g_{\scriptscriptstyle G})= k+bk+(c-1)(k+1)$.

\item \textit{ For  $a> b+1$:} Let $g_{\scriptscriptstyle G}=g_{\scriptscriptstyle k,G}$, where $g_{\scriptscriptstyle k,G}(u)=g_{\scriptscriptstyle k,G}(v_h)=g_{\scriptscriptstyle k,G}(v_p)=k$ and $g_{\scriptscriptstyle k,G}(v)=0$ for all other vertices $v$ in $G$. This realizes Case 4 achieving $\omega (g_{\scriptscriptstyle G})= k+bk+ck$.

\item \textit{ Otherwise:} Let $g_{\scriptscriptstyle G}=g_{\scriptscriptstyle \frac{k+1}{2},G}$, where $g_{\scriptscriptstyle \frac{k+1}{2},G}(u)=g_{\scriptscriptstyle \frac{k+1}{2},G}(v_{h1})=\frac{k+1}{2}$, $g_{\scriptscriptstyle \frac{k+1}{2},G}(v_w)=\frac{k-1}{2}$, $g_{\scriptscriptstyle \frac{k+1}{2},G}(v_p)=k$, and $g_{\scriptscriptstyle \frac{k+1}{2},G}(v)=0$ for all other vertices. This realizes Case 3 achieving $\omega (g_{\scriptscriptstyle G})= \frac{k+1}{2} + \frac{a(k-1)}{2} +  \frac{b(k+1)}{2}+ck$.
\end{itemize}

The final assertion follows directly from the graph isomorphism $S_{0,1,0}\cong S_{2,0,0}$.

\end{proof}

\noindent
Henceforth, for any chelicerate $T$ with $n \ge 3$ vertices, we denote by $g_{\scriptscriptstyle T}$ the optimal $k$-PSRDF on $T$ constructed in the proof of Proposition~\ref{chelodd}. Likewise, whenever applicable, for $i\in \{0, \frac{k-1}{2}, \frac{k+1}{2}, k\}$ we write $g_{\scriptscriptstyle i,T}$ to denote a minimum-weight $k$-PSRDF on $T$ constructed in the same proof, such that the weight assigned to its head is exactly $i$. 

We thus obtain the following sharp upper bounds for the perfect strong Roman $k$-domination number of chelicerates.
\begin{lemma}\label{lemma3}
Let $G \cong S_{a,b,c}$ be a chelicerate with $n \geq 3$ vertices. Then 
\begin{itemize}
  \item if $(a,b,c)\notin \{(1,1,0), (1,0,1), (2,1,0)\}$, we have $\gamma_k^{ps}(G)<\frac{(3k+1)n}{8}$;
  \item $\gamma_3^{ps}(G)\leq \frac{5n}{4}$ with equality for $S_{1,1,0}$;
  \item $\gamma_k^{ps}(G)\leq \frac{2kn}{5}$ with equality for $S_{1,0,1}\cong S_{2,1,0}$ for odd integers $k\geq 5$  and $S_{1,1,0}$ for $k=5$. 
\end{itemize}
\end{lemma}
\begin{proof}
By Proposition~\ref{chelodd}, we have $\gamma_k^{ps}(S_{1,0,1})=\gamma_k^{ps}(S_{2,1,0})=\frac{2kn}{5}$ and $\gamma_k^{ps}(S_{1,1,0})=\frac{(3k+1)n}{8}$. Moreover $\frac{2k}{5}\geq\frac{3k+1}{8}$ if and only if $k\geq 5$. Therefore, it suffices to assume that
$$(a,b,c)\notin\{(1,1,0),(1,0,1),(2,1,0)\},$$
and to show that $\gamma_k^{ps}(G)<\frac{(3k+1)n}{8}$.

Recall that $n=1+a+2b+3c$. We use the exact formula for $\gamma_k^{ps}(S_{a,b,c})$ given in Proposition~\ref{chelodd} and verify the above inequality case by case. Observe that, if $a=b+1$, then
$\frac{k+1}{2}+\frac{a(k-1)}{2})+\frac{b(k+1)}{2}+ck
= k+bk+ck$.

\noindent\textbf{Case 1.} $G\in\{S_{0,1,1}\}\cup\{S_{0,0,c}\mid 1\leq c<\frac{k+3}{2}\}$.

A direct computation gives
$$\gamma_k^{ps}(S_{0,1,1})=\frac{(3k+1)n}{8}-\frac{k+3}{4}<\frac{(3k+1)n}{8}.$$
Similarly, for $S_{0,0,c}$ we have
$$\gamma_k^{ps}(S_{0,0,c})=\frac{(3k+1)n}{8}-\frac{c(k-5)+3(k+3)}{8}<\frac{(3k+1)n}{8}.$$

\noindent\textbf{Case 2.} $a>b+1$.

Here $\gamma_k^{ps}(G)=k+bk+ck$. Using $n=1+a+2b+3c$ and simplifying, we obtain
$$\gamma_k^{ps}(G)=\frac{(3k+1)n}{8}-\frac{2k(a-b-2)+k(a+c-1)+n}{8}<\frac{(3k+1)n}{8}.$$

\noindent\textbf{Case 3.} $a\leq b+1$, $G\notin \{S_{0,1,0},S_{1,0,1},S_{1,1,0},S_{2,1,0},S_{0,1,1}\}\cup\{S_{0,0,c}\mid 1\leq c<\frac{k+3}{2}\}$.

If $a+c\geq 3$, then
$$\gamma_k^{ps}(G)=\frac{(3k+1)n}{8}-\frac{(k+3)(a+c-3)+2(k-1)(b-a+1)+8}{8}<\frac{(3k+1)n}{8}.$$
Now assume that $a+c<3$. Then a straightforward computation yields the desired strict inequality in each of the following subcases.
$(a=0,\,b\geq 2,\,c=0)$, $(a=1,\,b\geq 2,\,c=0)$, $(a=0,\,b\geq  2,\,c=1),$
$(a=1,\,b\geq 1,\,c=1)$, $(a=2,\,b\geq 2,\,c=0)$, $(a=0,\,b\geq 1\,\,c=2)$.
\end{proof}

For our main result in this section, we need the following remark.

\begin{remark}\label{remark3}
By Lemma~\ref{lemma3}, for any chelicerate $S_{a,b,c}$ of order $n \geq 3$, 
one can verify $\gamma_k^{ps}(S_{a,b,c})\leq \frac{3kn}{7}-E_k < \frac{3kn}{7}$, where $E_3=\frac{1}{7}$, $E_5=\frac{4}{7}$ and $E_k=\frac{k}{7}$ for odd integers $k\geq 7$. Moreover, equality
 $\gamma_k^{ps}(S_{a,b,c}) = \frac{3kn}{7} - E_k$ is attained for $S_{1,1,0}$ when $k \in \{3,5,7\}$, and for
 $S_{1,0,1} \cong S_{2,1,0}$ when $k \geq 7$.

Now, let $G \cong S_{a,b,0}$ be a chelicerate of order $n \geq 3$ 
with $b \geq 1$ and $(a,b)\neq (0,1)$, which forms a spider. By Proposition~\ref{chelodd}, the function $g_{\scriptscriptstyle G}$ satisfies 
$g_{\scriptscriptstyle G} = g_{\scriptscriptstyle \frac{k+1}{2}, G}$ if $a \leq b+1$, and $g_{\scriptscriptstyle G} 
= g_{\scriptscriptstyle k, G}$ otherwise. Moreover, since $n = 1 + a + 2b$, for $i \in \{\frac{k+1}{2}, k\}$, 
the weight of $g_{\scriptscriptstyle i, G}$ is given by $\omega(g_{\scriptscriptstyle i, G}) = \frac{3kn}{7} - A_{i,a,b}$, 
where
 $$ A_{i,a,b}=
\begin{cases}
\frac{k(5b-a-1)+7a-7b-7}{14}, & \text{if }  i=\frac{k+1}{2};\\
\frac{k(3a-b-4)}{7}, & \text{if } i=k.
\end{cases} $$  
For convenience, we denote $A_{\frac{k+1}{2}, a, b}$ (resp. $A_{k, a, b}$) when $a\leq b+1$ (resp. $a> b+1$) with $A_{a,b}$ and set $A_{0,1}=\frac{2k}{7}$. Hence $\omega (g_{\scriptscriptstyle G})=\frac{3kn}{7} - A_{a,b}$. Furthermore, one can verify that for $G \in \{S_{0,2,0}, S_{1,1,0}\}$, we have 
$\omega(g_{\scriptscriptstyle G}) \leq \omega(g_{\scriptscriptstyle 0, G}) < \frac{3kn}{7}$. 
 If $G \cong S_{1,2,0}$, then 
$\omega(g_{\scriptscriptstyle G}) = 2k+1$ and $\omega(g_{\scriptscriptstyle 0, G}) = \frac{5k+1}{2}$. If $G \cong S_{2,1,0}$, then $\omega(g_{\scriptscriptstyle G}) =  2k$ 
and $\omega(g_{\scriptscriptstyle 0, G}) = 2k+1$.
Consequently, for $G \in \{S_{1,2,0}, S_{2,1,0}\}$, it follows that 
$\omega(g_{\scriptscriptstyle G}) \leq \frac{3kn}{7}-\frac{k}{7}$ and $\omega (g_{\scriptscriptstyle 0, G}) \leq \omega(g_{\scriptscriptstyle G})+\frac{k-1}{2}$.
\end{remark}

We are now ready to prove the main result of this section, which
generalizes Theorem~1 of~\cite{perfect3}.
\begin{theorem}\label{todd}
Let $T$ be a tree of order $n \ge 3$. Then $\gamma_k^{ps}(T) \leq \frac{3kn}{7}-E_k $, where $E_3=\frac{1}{7}$, $E_5=\frac{4}{7}$ and $E_k=\frac{k}{7}$ for odd integers $k\geq 7$. Moreover the equality holds for $S_{1,1,0}$ when $k \in \{3,5,7\}$, and for
 $S_{1,0,1} \cong S_{2,1,0}$ when $k \geq 7$.
\end{theorem}
\begin{proof}
We proceed by induction on $n$. For any graph $H$, let $|H|$ denote its order. By Remark~\ref{remark3}, 
the result holds for all chelicerates. Hence, we may assume that $T$ is a tree of order $n \geq 6$ that is not a chelicerate, 
and that the assertion holds for every tree of order less than $n$. Let $P = v_1 \dots v_{d+1}$ be a diametral path of $T$, where 
$d = \operatorname{diam}(T)$. We root $T$ at $v_1$ and select $P$ such that $\deg_T (v_d)$ is maximized.

Throughout the proof, for any subtree $T'$ under consideration, let $f'$ denote a $\gamma_k^{ps}(T')$-function which, 
by Lemma~\ref{odd}, can be chosen to satisfy $f'(v) \in \{0, \frac{k-1}{2}, \frac{k+1}{2}, k\}$ for all $v \in V(T')$. 
We construct a $k$-PSRDF $f$ on $T$ of weight at most $\frac{3kn}{7}-E_k$ by considering the following cases.

\noindent \textbf{Case 1.} $T$ has a vertex $u$  with at least three leaves and a child $w$ such that $T_w$ is a spider with head $w$ and at least three vertices.

Let $T'=T\setminus T_w$. Then $f'(u)\geq \frac{k+1}{2}$ since $u$ has three leaf neighbors. Define $f=f'$ on $T'$. When $T_w\cong S_{0,1,0}$ and $w', w''$ are respectively child and grandchild of $w$, if $f(u)=k$, define $f(w)=f(w')=0$ and $f(w'')=k$; else if $f(u)=\frac{k+1}{2}$, define $f(w)=0$, $f(w')=\frac{k+1}{2}$ and $f(w'')=\frac{k-1}{2}$. Otherwise define $f=g_{\scriptscriptstyle T_w}$ on $T_w$. Therefore $f$ is a $k$-PSRDF on $T$ with weight less than $\frac{3kn}{7}-E_k$ by inductive hypothesis and Remark~\ref{remark3}.

\noindent \textbf{Case 2.} $T$ has a vertex $u$ which has a child $w$ of degree three all of whose children are leaves.

Let $x$ and $y$ be the children of $w$. For $k=3$, let $T'=T\setminus x$. Define $f=f'$ on $T'$. If $f'(w)\geq 2$, set $f(x)=3-f'(w)$;  if $f'(w)=1$, set $f(x)=2$ and reduce the value $f(w)$  to zero;  if $f'(w)=0$, $f'(y)=3$, set $f(x)=2$ and reduce $f(y)$ to $2$; finally if $f'(w)=0$, $f'(y)=2$, set $f(x)=0$ and redefine $f(w)=3$ and $f(y)=0$. Hence $f$ is a $k$-PSRDF  of weight at most $\omega (f')+1$  and so inductive hypothesis implies
$$\omega (f)\leq \omega (f')+1\leq \frac{9(n-1)}{7}-\frac{1}{7}+1<\frac{9n}{7}-\frac{1}{7}.$$

For $k\geq 5$, let $T' = T \setminus T_w$. Define $f= f'$ on $T'$. If $f'(u) \geq \frac{k+1}{2}$, we set $f(w) = k$ and $f(x) =f(y)= 0$; otherwise, we set $f(w) = 0$ and $f(x) =f(y) = \frac{k+1}{2}$. It is straightforward to verify that $f$ is a $k$-PSRDF on $T$. By the inductive hypothesis, we obtain $$\omega(f) \leq \omega(f') + k + 1 \leq \frac{3k(n-3)}{7}-E_k + k + 1 < \frac{3kn}{7}-E_k.$$

\noindent \textbf{Case 3.} $T$ has a vertex $u$ whose children are partitioned into three sets: $\{w_{i,j} \mid 1 \le i \le 3, \, 1 \le j \le s_i\}$. Specifically, for each valid index $j$: $w_{1,j}$ is a leaf; $w_{2,j}$ is a support vertex with a unique leaf child $w'_{2,j}$; and $T_{w_{3,j}}$ is a spider $S_{a_j, b_j,0}$ with head $w_{3,j}$ and at least three vertices. Also there exists $1\leq r \leq s_3$  with $a_r>b_r+1$ and $T_{w_{3,r}}\not\in \{ S_{2,0,0} ,  S_{3,1,0}\}$.

Let $u$ be such a vertex with parent $w$. By Case 1, we may assume $s_1\leq 2$. Let $T'$ be the subgraph of $T$ obtained by deleting all descendants of $u$. If $f'(u) = k$, then the minimality of $\omega(f')$ implies $f'(w) = 0$. By redefining $f'(u) = \frac{k+1}{2}$ and $f'(w) = \frac{k-1}{2}$, we may thus assume without loss of generality that $f'(u) \le \frac{k+1}{2}$. Since $d=\diam (T)$, $T$ is not a chelicerate and $\deg_T(v_d)$ is maximized, $|T'| \ge 3$.  Define $f = f'$ on $T'$; $f(w_{1,j}) = \frac{k-1}{2}$ for $1 \leq j \leq s_1$; $f(w_{2,j}) = 0, f(w'_{2,j})=\frac{k+1}{2}$ for $1 \leq j \leq s_2$;  for $1\leq j \leq s_3$ with $T_{w_{3,j}}\cong S_{0,1,0}$ set $f(w_{3,j})=0$, $f(w'_{3,j})=\frac{k+1}{2}$ and $f(w''_{3,j})=\frac{k-1}{2}$ where $w'_{3,j}, w''_{3,j}$ are respectively the child and grandchild of $w_{3,j}$; for remaining $1\leq j \leq s_3$, set $f=g_{\scriptscriptstyle T_{w_{3,j}}}$ on $T_{w_{3,j}}$. If $f'(u) \le \frac{k-1}{2}$, we further increase $f(u)$ to $\frac{k+1}{2}$. Therefore $f$ is a $k$-PSRDF on $T$ and by the inductive hypothesis and Remark~\ref{remark3} we obtain
 \begin{align}\label{eq5}
\nonumber \omega(f) &\le \omega(f') + \frac{s_1(k-1)}{2} + \frac{s_2(k+1)}{2} + \sum_{j=1}^{s_3} \omega (g_{\scriptscriptstyle T_{w_{3,j}}}) + \frac{k+1}{2} \\
\nonumber &\leq (\frac{3k(n - s_1 - 2s_2 -\sum_{j=1}^{s_3} | T_{w_{3,j}}| )}{7}-E_k) + \frac{s_1(k-1)}{2} + \frac{s_2(k+1)}{2} \\
& \nonumber \quad +\sum_{j=1}^{s_3} (\frac{3k|T_{w_{3,j}}|}{7}-A_{a_j,b_j}) + \frac{k+1}{2} \\
&= \frac{3kn}{7}-E_k - \frac{s_1(7-k) + s_2(5k-7)  +14\sum_{j=1}^{s_3}  A_{a_j,b_j}- 7k - 7}{14}.
\end{align}
To analyze this inequality, let $F=s_1(7-k) + s_2(5k-7)  +14\sum_{j=1}^{s_3} A_{a_j,b_j}- 7k - 7$. Because 
$T_{w_{3,r}}\notin \{S_{2,0,0}, S_{3, 1, 0}\}$ and $a_r>b_r+1$, we should have $3a_r-b_r\geq 9$. 
Since $s_2(5k-7) \geq 0$, by  $s_1\leq 2$ and Remark~\ref{remark3},  we obtain
 \begin{align*}
 F&\geq s_1(7-k)+14 A_{a_r, b_r}-7k-7\\
 &=s_1(7-k)+2k(3a_r-b_r-4)-7k-7\\
& \geq (7-k)s_1+3k-7>0,
 \end{align*}
 which yields the result, by \ref{eq5}.

By applying Cases 2 and 3 for $u=v_{d-1}$ and also $u=v_{d-2}$, hereafter we may assume  for all choices of the diametral path $P$, $T_{v_{d-1}}\cong S_{a,b,0}$ with head $v_{d-1}$ such that either $(a,b)=(3,1)$ or $a\leq b+1$, $b\geq 1$.

\noindent \textbf{Case 4.} $T_{v_{d-1}}\not\in \{S_{0,1,0}, S_{0,2,0}, S_{1,1,0}, S_{2,1,0}\}$ and either $k \ge 5$, or $k = 3$ with $T_{v_{d-1}} \not\cong S_{1,2,0}$.

Under these conditions, we have  $|T_{v_{d-1}}| \ge 7$ or $T_{v_{d-1}}\cong S_{3,1,0}$ or $T_{v_{d-1}}\cong S_{1,2,0}, k\geq 5$. Let $T'$ be the tree obtained from $T \setminus T_{v_{d-1}}$ by adding three new vertices $u_1, u_2, u_3$ along with the edges $v_{d-2}u_1$, $v_{d-2}u_2$, and $u_2u_3$. Furthermore, let $h$ be the restriction of $f'$ to $T \setminus T_{v_{d-1}}$. Note that if $f'(v_{d-2}) \ge \frac{k+1}{2}$, 
then a total weight of $k$ is assigned to the vertices $u_1, u_2$ and $u_3$, and thus $\omega(h) = \omega(f') - k$; 
whereas if $f'(v_{d-2}) \le \frac{k-1}{2}$, a total weight of $\frac{3k+1}{2}$ is assigned to these vertices, implying 
$\omega(h) = \omega(f') - \frac{3k+1}{2}$.  Define $f = h$ on $T \setminus T_{v_{d-1}}$ and $f = g_{\scriptscriptstyle T_{v_{d-1}}}$ on $T_{v_{d-1}}$. When $T_{v_{d-1}}\not \cong S_{3,1,0}$, which yields to $f(v_{d-1})=\frac{k+1}{2}$, if $f'(v_{d-2}) = 0$ and the domination condition at $v_{d-2}$ under $f'$ is satisfied solely by the new vertices $u_1$ and $u_2$, we increase the value of $v_{d-2}$ from zero to $\frac{k-1}{2}$. When $T_{v_{d-1}}\cong S_{3,1,0}$, which yields to $f(v_{d-1})=k$, if either $f'(v_{d-2}) = \frac{k-1}{2}$ or $f'(v_{d-2})=0$ and the domination condition at $v_{d-2}$ under $f'$ isn't satisfied solely by the new vertices $u_1$ and $u_2$, redefine $f=g_{ \scriptscriptstyle \frac{k+1}{2}, S_{3,1,0}}$ on $T_{v_{d-1}}$. One readily verifies that $f$ is a $k$-PSRDF on $T$. The weight of $f$ satisfies
 $$\omega(f) = \omega(h) + \omega(g_{\scriptscriptstyle T_{v_{d-1}}}) = \omega(f') + \omega(g_{\scriptscriptstyle T_{v_{d-1}}}) - k,$$ if $f'(v_{d-2}) \ge \frac{k+1}{2}$; and since $\omega(g_{\scriptscriptstyle \frac{k+1}{2},  S_{3,1,0}})=\omega(g_{\scriptscriptstyle S_{3,1,0}})+\frac{k-1}{2}$,
 $$\omega(f) \le \omega(h) + \omega(g_{\scriptscriptstyle T_{v_{d-1}}}) + \frac{k-1}{2} = (\omega(f') - \frac{3k+1}{2}) + \omega(g_{\scriptscriptstyle T_{v_{d-1}}}) + \frac{k-1}{2} = \omega(f') + \omega(g_{\scriptscriptstyle T_{v_{d-1}}}) - k - 1,$$ 
if $f'(v_{d-2}) \le \frac{k-1}{2}$. Consequently, by applying the inductive hypothesis, Proposition~\ref{chelodd} and Remark~\ref{remark3}, we deduce
$$\omega(f) \leq \omega(f') + \omega(g_{\scriptscriptstyle T_{v_{d-1}}}) - k \leq (\frac{3k(n - 3)}{7}-E_k) +2k-k <\frac{3kn}{7}-E_k,$$
if $T_{v_{d-1}}\cong S_{3,1,0}$; and
\begin{align}\label{eq4}
\omega(f) &\le \omega(f') + \omega(g_{\scriptscriptstyle T_{v_{d-1}}}) - k \nonumber\\
&\leq (\frac{3k(n - |T_{v_{d-1}}| + 3)}{7}-E_k) + (\frac{3k|T_{v_{d-1}}|}{7} - \frac{k(5b-a-1)+7a-7b-7}{14}) - k \nonumber \\
&=\frac{3kn}{7}-E_k-\frac{k(5b-a-5)+7a-7b-7}{14},
\end{align}
if $T_{v_{d-1}}\not \cong S_{3,1,0}$. To analyze this inequality, let $F = k(5b-a-5)+7a-7b-7$. For $k \ge 3$ and $|T_{v_{d-1}}|\geq 7$, we observe that $F\geq 4|T_{v_{d-1}}|-26>0$. For $k\geq 5$ and $T_{v_{d-1}}\cong S_{1,2,0}$, we have $F=4k-14>0$. Thus \ref{eq4} directly yields $\omega(f) < \frac{3kn}{7}-E_k$.

 \noindent \textbf{Case 5.} $T_{v_{d-1}} \in \{S_{0,1,0}, S_{0,2,0}, S_{1,1,0}\}$.
 
Let $T' = T \setminus T_{v_{d-1}}$. Since $T$ is not a chelicerate, $|T'| \ge 3$. We define $f = f'$ on $T'$ and extend $f$ to the vertices of $T_{v_{d-1}}$ as follows.

Suppose $T_{v_{d-1}}\cong S_{0,1,0}$. If $f'(v_{d-2}) = k$, we set $f(v_{d-1}) = f(v_d) = 0$, $f(v_{d+1}) = k$; if $f'(v_{d-2}) = \frac{k+1}{2}$, we set $f(v_{d-1}) = 0$, $f(v_d) = \frac{k+1}{2}$, $f(v_{d+1}) = \frac{k-1}{2}$; and if $f'(v_{d-2}) \le \frac{k-1}{2}$, we set $f(v_{d-1}) = f(v_{d+1}) = 0$, $f(v_d) = k$. In all cases, $f$ is a $k$-PSRDF on $T$ with weight $\omega(f') + k$. By the inductive hypothesis, we deduce
 $$\omega(f) = \omega(f') + k \leq (\frac{3k(n-3)}{7}-E_k) + k < \frac{3kn}{7}-E_k.$$ 
 Now suppose $T_{v_{d-1}} \in \{S_{0,2,0}, S_{1,1,0}\}$. If $f'(v_{d-2}) \ge \frac{k+1}{2}$, we set $f = g_{\scriptscriptstyle  T_{v_{d-1}}}$ on $T_{v_{d-1}}$; otherwise, if $f'(v_{d-2}) \le \frac{k-1}{2}$, we set $f = g_{\scriptscriptstyle 0, T_{v_{d-1}}}$ on $T_{v_{d-1}}$. It is readily verified that $f$ is a $k$-PSRDF on $T$ of weight at most $\omega(f') + \omega(g_{\scriptscriptstyle 0, T_{v_{d-1}}})$. Consequently, the inductive hypothesis, Remark~\ref{remark3}, and the relation $n = |T'| + |T_{v_{d-1}}|$ yields $\omega (f)<\frac{3kn}{7}-E_k$.

\noindent\textbf{Case 6.} Either $k \ge 5$ and $T_{v_{d-1}} \cong S_{2,1,0}$, or $k = 3$ and $T_{v_{d-1}} \in \{S_{1,2,0}, S_{2,1,0}\}$.

By considering Case 3 for $u=v_{d-2}$ and previous cases the children of $v_{d-2}$ can be partitioned into three sets: $\{w_{i,j} \mid 1 \le i \le 3, \, 1 \le j \le s_i\}$, where $0\leq s_1 \leq 2$, $s_2\geq 0$ and $s_3 \ge 1$. Specifically, for each valid index $j$: $w_{1,j}$ is a leaf; $w_{2,j}$ is a support vertex with a unique leaf child $w'_{2,j}$; $T_{w_{3,j}} \cong S_{2,1,0}$ for each $1\leq j \leq r$; and $T_{w_{3,j}} \cong S_{1,2,0}$ for each $r+1\leq j \leq s_3$.  Notice if $k\ge 5$, $r=s_3$. We proceed by considering the values of $s_1$, $s_2$ and $s_3$.

\noindent \textbf{Subcase 6.1.} $s_3 \ge 2$.

Let $z$ be a child of $v_{d-2}$, distinct from $v_{d-1}$, such that $T_z \in \{S_{2,1,0}, S_{1,2,0}\}$, and let $T'$ be the tree obtained from $T \setminus (T_{v_{d-1}} \cup T_z)$ by adding three new vertices $u_1, u_2, u_3$ together with the edges $v_{d-2}u_1$, $v_{d-2}u_2$ and $u_2u_3$. Furthermore, let $h$ be the restriction of $f'$ to $T \setminus (T_{v_{d-1}} \cup T_z)$. Analogous to Case~4, if $f'(v_{d-2}) \ge \frac{k+1}{2}$, then $\omega(h) = \omega(f') - k$; while if $f'(v_{d-2}) \le \frac{k-1}{2}$, we have $\omega(h) = \omega(f') - \frac{3k+1}{2}$. Define $f = h$ on $T \setminus (T_{v_{d-1}} \cup T_z)$ and $f = g_{\scriptscriptstyle T_{v_{d-1}}}$ on $T_{v_{d-1}}$. If either $f'(v_{d-2}) \ge \frac{k+1}{2}$, or $f'(v_{d-2}) = 0$ and the domination condition at $v_{d-2}$ under $f'$ is satisfied exclusively by the new vertices $u_1$ and $u_2$, we set $f = g_{\scriptscriptstyle T_z}$ on $T_z$; otherwise, we set $f = g_{\scriptscriptstyle 0, T_z}$ on $T_z$. It is straightforward to verify that $f$ is a $k$-PSRDF on $T$. By Remark~\ref{remark3} we obtain
 $$\begin{aligned}
\omega(f) &= \omega(h) + \omega(g_{\scriptscriptstyle T_{v_{d-1}}}) + \omega(g_{\scriptscriptstyle T_z})\\
&\le (\omega(f') - k) + (\frac{3k|T_{v_{d-1}}|}{7} - \frac{k}{7}) + (\frac{3k|T_z|}{7} - \frac{k}{7}) \\
&= \omega(f') + \frac{3k|T_{v_{d-1}}|}{7} + \frac{3k|T_z|}{7} - \frac{9k}{7},
\end{aligned}$$ if $f'(v_{d-2}) \ge \frac{k+1}{2}$; and
 $$\begin{aligned}
\omega(f) &\le \omega(h) + \omega(g_{\scriptscriptstyle T_{v_{d-1}}}) + \omega(g_{\scriptscriptstyle 0, T_z}) \\
&\le (\omega(f') - \frac{3k+1}{2}) + (\frac{3k|T_{v_{d-1}}|}{7} - \frac{k}{7}) + (\frac{3k|T_z|}{7} -\frac{k}{7}+\frac{k-1}{2}) \\
&< \omega(f') + \frac{3k|T_{v_{d-1}}|}{7} + \frac{3k|T_z|}{7} - \frac{9k}{7},
\end{aligned}$$ 
if $f'(v_{d-2}) \le \frac{k-1}{2}$. Therefore, in both scenarios, by the inductive hypothesis,
$$\begin{aligned}
\omega(f) &\leq \omega(f') + \frac{3k|T_{v_{d-1}}|}{7} + \frac{3k|T_z|}{7} - \frac{9k}{7}\\
& \leq (\frac{3k(n - |T_{v_{d-1}}| - |T_z| + 3)}{7}-E_k) + \frac{3k|T_{v_{d-1}}|}{7} + \frac{3k|T_z|}{7} - \frac{9k}{7} = \frac{3kn}{7}-E_k.
\end{aligned}$$ 
Note that if equality holds in the second inequality, then, by the
structure of $T'$ and the inductive hypothesis, we have
 $T' \cong S_{1,1,0}$ and $k \in \{3,5,7\}$. However, since
$\omega (g_{\scriptscriptstyle 0, S_{1,1,0}})=\omega (g_{\scriptscriptstyle \frac{k+1}{2}, S_{1,1,0}})$,
one may choose $f'$ such that $f'(v_{d-2}) \leq \tfrac{k-1}{2}$.
Hence the first inequality is strict.
 
\noindent \textbf{Subcase 6.2.} $s_1 \le 2$, $s_3 = 1$, and either $s_2 \ge 3$, or $s_2 = 2, k \ge 5$, or $s_1 = s_2 = 2, k = 3$.

Use the argument in Case 3 for $u=v_{d-2}$. Since $s_3=1$ and $A_{a_1, b_1}\geq \frac{k}{7}$ by Remark~\ref{remark3}, Relation~\ref{eq5} and the subcase conditions, imply
 \begin{align*}
 \omega(f) &\le \frac{3kn}{7}-E_k - \frac{s_1(7-k) + s_2(5k-7) +14A_{a_1,b_1}- 7k - 7}{14}\\
 &\leq \frac{3kn}{7}-E_k - \frac{s_1(7-k) + s_2(5k-7) -5k - 7}{14}< \frac{3kn}{7}-E_k.
 \end{align*}

\noindent \textbf{Subcase 6.3.} $s_1 = 2$, $s_2 \le 1$, $s_3 = 1$.

Let $T'$ be the tree obtained from $T \setminus T_{v_{d-2}}$ by adding three new vertices $u_1, u_2, u_3$ along with the edges $v_{d-3}u_1$, $v_{d-3}u_2$ and $u_2u_3$, and let $h$ be the restriction of $f'$ to $T \setminus T_{v_{d-2}}$. Analogous to Case 4, if $f'(v_{d-3}) \ge \frac{k+1}{2}$, then $\omega(h) = \omega(f') - k$; while if $f'(v_{d-3}) \le \frac{k-1}{2}$, we have $\omega(h) = \omega(f') - \frac{3k+1}{2}$. Define $f = h$ on $T \setminus T_{v_{d-2}}$ and set $f = g_{\scriptscriptstyle T_{v_{d-1}}}$ on $T_{v_{d-1}}$. Observe that $T_{v_{d-2}} \setminus T_{v_{d-1}} \cong S_{2,s_2, 0}$. If either $f'(v_{d-3}) \ge \frac{k+1}{2}$, or $f'(v_{d-3}) = 0$ and the domination condition at $v_{d-3}$ under $f'$ is satisfied exclusively by the new vertices $u_1$ and $u_2$, we define $f = g_{\scriptscriptstyle k, S_{2,s_2,0}}$ on $T_{v_{d-2}} \setminus T_{v_{d-1}}$. By Remark~\ref{remark3}, this yields
 $$\begin{aligned}
\omega(f) &= \omega(h) + \omega(g_{\scriptscriptstyle T_{v_{d-1}}}) + \omega(g_{\scriptscriptstyle k, S_{2,s_2,0}}) \\
&\leq (\omega(f') - k) + (\frac{3k|T_{v_{d-1}}|}{7} - \frac{k}{7}) + (s_2 k + k) \\
&= \omega(f') + \frac{3k|T_{v_{d-1}}|}{7} - \frac{k}{7} + s_2 k.
\end{aligned}$$ Otherwise, we define $f = g_{\scriptscriptstyle \frac{k+1}{2}, S_{2,s_2,0}}$ on $T_{v_{d-2}} \setminus T_{v_{d-1}}$. Consequently,
 $$\begin{aligned}
\omega(f) &= \omega(h) + \omega(g_{\scriptscriptstyle T_{v_{d-1}}}) + \omega(g_{\scriptscriptstyle \frac{k+1}{2}, S_{2,s_2,0}}) \\
&\leq (\omega(f') - \frac{3k+1}{2}) + (\frac{3k|T_{v_{d-1}}|}{7} - \frac{k}{7}) + (\frac{s_2(k+1)}{2} + \frac{3k-1}{2}) \\
&< \omega(f') + \frac{3k|T_{v_{d-1}}|}{7} - \frac{k}{7} + s_2 k.
\end{aligned}$$ Recalling that $|T'| = n - |T_{v_{d-1}}| - 2s_2$ and $s_2 \le 1$, the inductive hypothesis yields
 $$\begin{aligned}
\omega(f) &\leq \omega(f') + \frac{3k|T_{v_{d-1}}|}{7} - \frac{k}{7} + s_2 k \\
&\leq (\frac{3k(n - |T_{v_{d-1}}| - 2s_2)}{7}-E_k) + \frac{3k|T_{v_{d-1}}|}{7} - \frac{k}{7} + s_2 k \\
&= \frac{3kn}{7}-E_k - \frac{k(1 - s_2 )}{7} \leq \frac{3kn}{7}-E_k.
\end{aligned}$$
By the same argument as in Subcase~6.1, equality cannot occur.

\noindent \textbf{Subcase 6.4.}  $s_1 \le 1$, $s_2 \le 2$, $s_3 = 1$. 

Let $T' = T \setminus T_{v_{d-2}}$. Since $T$ is not a chelicerate, we have $|T'| \ge 2$. If $|T'| = 2$, then $d=5$ and $T \setminus T_{v_4} \cong S_{s_1, 1+s_2, 0}$ with head $v_3$. We define $f = g_{\scriptscriptstyle T_{v_4}}$ on $T_{v_4}$ and if $s_1=s_2=0$, define $f(v_1)=\frac{k-1}{2}$, $f(v_2)=\frac{k+1}{2}$ and $f(v_3)=0$; otherwise define $f = g_{\scriptscriptstyle S_{s_1, 1+s_2, 0}}$ on $T \setminus T_{v_4}$. Then $f$ is a $k$-PSRDF on $T$ with weight less than $\frac{3kn}{7}-E_k$ by Remark~\ref{remark3} and the relation $n = |T_{v_4}| + |T \setminus T_{v_4}|$. Assume now that $|T'| \ge 3$. Define $f=f'$ on $T'$ and $f = g_{\scriptscriptstyle T_{v_{d-1}}}$ on $T_{v_{d-1}}$ and obtain a $k$-PSRDF $f$ on $T$ by defining $f$ on $T_{v_{d-2}}\setminus T_{v_{d-1}}$ in each of the following situations.

\noindent \textbf{6.4.1.} $(s_1, s_2)\neq (0,0)$ and $f'(v_{d-3})\geq \frac{k+1}{2}$.

Define $f(v_{d-2})=\frac{k+1}{2}$, $f(w_{2,j})=0$, $f(w'_{2,j})=\frac{k+1}{2}$ for $1\leq j \leq s_2$ and $f(w_{1,j})=\frac{k-1}{2}$ for $1\leq j \leq s_1$, in which case by Remark~\ref{remark3} and the inductive hypothesis we have
$$\begin{aligned}
\omega (f)&=\omega (f')+\omega (g_{\scriptscriptstyle T_{v_{d-1}}})+\frac{k+1}{2}+\frac{s_1(k-1)}{2}+\frac{s_2(k+1)}{2}\\
&\leq (\frac{3k(n-|T_{v_{d-1}}|-1-s_1-2s_2)}{7}-E_k)+(\frac{3k|T_{v_{d-1}}|}{7}-\frac{k}{7})+\frac{k+1}{2}
+\frac{s_1(k-1)}{2}+\frac{s_2(k+1)}{2}\\
&=\frac{3kn}{7}-E_k-\frac{s_1(7-k)+s_2(5k-7)+k-7}{14}\le \frac{3kn}{7}-E_k.
\end{aligned}$$ 
Equality holds when $T_{v_{d-1}}\cong S_{2,1,0}$, $s_1=1$, $s_2=0$, $f'(v_{d-3})\geq \frac{k+1}{2}$ and by the inductive hypothesis either $T'\cong S_{1,1,0}$ with $k \in \{3,5,7\}$ or
 $T' \cong S_{2,1,0}$ with $k \geq 7$. Hence by an argument similar to that of Subcase~6.1 we have $T' \cong S_{2,1,0}$ with $k \geq 7$, and $v_{d-3}$ is the head of $T'$. However, in this case, defining $f=g_{\scriptscriptstyle S_{2,1,0}}$ on $T_{v_{d-1}}$, $f=g_{\scriptscriptstyle 0, S_{2,1,0}}$ on $T'$, $f(v_{d-2})=0$ and $f(w_{1,1})=\frac{k+1}{2}$, yields a $k$-PSRDF $f$ on $T$ of weight less than $\frac{3kn}{7}-E_k$.

\noindent \textbf{6.4.2.} $(s_1, s_2)\neq (0,0)$ and $f'(v_{d-3})\leq \frac{k-1}{2}$.

Define $f(v_{d-2}) = 0$, if $s_1=1$, set $f(w_{1,1}) = \frac{k+1}{2}$; else if $s_1=0$, set $f(w_{2,1}) = \frac{k+1}{2}$ and $f(w'_{2,1}) = \frac{k-1}{2}$. Set $f(w_{2,j}) = 0$ and $f(w'_{2,j}) =k$ for remaining $1 \le j \le s_2$. Applying the inductive hypothesis, Remark~\ref{remark3} and the subcase conditions we obtain
 $$\begin{aligned}
\omega(f) &= \omega(f') + \omega(g_{\scriptscriptstyle T_{v_{d-1}}}) + \frac{s_1(k+1)}{2} + s_2 k \\
&\leq (\frac{3k(n - |T_{v_{d-1}}| - 1-s_1 - 2s_2)}{7}-E_k) + (\frac{3k|T_{v_{d-1}}|}{7} - \frac{k}{7}) + \frac{s_1(k+1)}{2} + s_2 k \\
&= \frac{3kn}{7}-E_k - \frac{k(8-s_1 - 2s_2) - 7s_1}{14} < \frac{3kn}{7}-E_k.
\end{aligned}$$ 

\noindent \textbf{6.4.3.} $(s_1,s_2)=(0,0)$.

When $f'(v_{d-3})\leq \frac{k-1}{2}$, set $f(v_{d-2})=\frac{k-1}{2}$. 
When $f'(v_{d-3})= \frac{k+1}{2}$, set $f(v_{d-2})=0$. Otherwise when $f'(v_{d-3})= k$, set $f(v_{d-2})=0$ and redefine $f=g_{\scriptscriptstyle 0, T_{v_{d-1}}}$ on $T_{v_{d-1}}$. Hence by inductive hypothesis and Remark~\ref{remark3}
$$\begin{aligned}
\omega (f)&\leq \omega (f')+\omega (g_{\scriptscriptstyle T_{v_{d-1}}})+\frac{k-1}{2}\\
&\leq (\frac{3k(n-|T_{v_{d-1}}|-1)}{7}-E_k)+(\frac{3k|T_{v_{d-1}}|}{7} - \frac{k}{7}) +\frac{k-1}{2}\\
&=\frac{3kn}{7}-E_k-\frac{k+7}{14}<\frac{3kn}{7}-E_k.
\end{aligned}$$
This completes the proof.
\end{proof}

We end this paper by presenting the exact value of perfect strong Roman $k$-domination number of any rooted tree of height two, for $k\geq 2$.
\begin{remark}\label{remark4}
If $T$ is a rooted  tree with height two which is not a chelicerate, one can find the exact value of $\gamma_k^{ps}(T)$ by means of the used procedure in the proofs of Propositions~\ref{chel} and \ref{chelodd}. Indeed suppose $u$ is the root of $T$ and $w_1, \dots , w_d$ are all children of $u$ of degree at least four all of whose children are leaves.  Then to define an optimal $k$-PSRDF $f$ on $T$, for odd integers $k\geq 3$, each $w_i$ should be a defender; and for even integers $k\geq 2$ the cost of defending by each $w_i$ is considerably less than the cost of not defending  under $f$. Also $T\setminus (\cup_{i=1}^d T_{w_i})$ is a chelicerate $S_{a,b, c}$ with head $u$. In this case let $T$ be denoted by $S_{a,b,c,d}$. By checking the exceptions under which the optimum weight of a $k$-PSRDF $f$ on $S_{a,b,c}$ can be gained by assigning zero to $u$, one can verify $\gamma_k^{ps}(S_{0,1,0,1})=2k$ and when $(a,b,c,d)\neq (0,1,0,1)$ for even $k\geq 2$ we have
 $$\gamma_k^{ps}(S_{a,b,c,d})=\begin{cases}
\gamma_k^{ps}(S_{a,b,c})+\frac{k}{2}+dk, & \text{if } (a,b,c)\in \{ (0,1,1),(0,1,0), (0,0,1), (1,0,1)\};\\
\gamma_k^{ps}(S_{a,b,c})+dk, & \text{otherwise};
\end{cases}$$
 and for odd $k\geq 3$ we have
$$
\gamma_k^{ps}(S_{a,b,c,d})=
\begin{cases}
k+c(k+1), & \text{if } G\in \{S_{0,0,c} \mid 0\leq c <\frac{k+1}{2}, d=1\}; \\
k+bk+ck+dk, & \text{if } a> b+1; \\
\frac{k+1}{2} + \frac{a(k-1)}{2} + \frac{b(k+1)}{2} + ck+dk, & \text{otherwise}.
\end{cases}
$$

\end{remark}

\textbf{Acknowledgments:} The authors acknowledge the use of Grok (developed by xAI) for English language polishing. This AI tool was employed exclusively for grammatical refinement and improvement of readability. The authors take full responsibility for the content of the manuscript.


\begin{thebibliography}{99}
\bibitem{coc} {\sc Cockayne, E. J.; Dreyer Jr. P. A.; Hedetniemi, S. M.; Hedetniemi, S. T.,} {\it Roman domination in graphs.} Discrete Math. 278 (2004), 11--22.

\bibitem{perfect3} {\sc Egunjobi, A. T.; Haynes, T. W.,} {\it Perfect double Roman domination of trees.} Discrete Appl. Math. 284 (2020), 71--85.

\bibitem{G+M} {\sc Godsil, C. D.; McKay, B. D.,} {\it A new graph product and its spectrum.} Bull. Austral. Math. Soc. 18 (1978), no. 1, 21--28.

\bibitem{perfect4} {\sc Hao, G.; Jalilolghadr, P.; Mojdeh, D. A.,} {\it Perfect double Italian domination of a graph.} AKCE Int. J. Graphs Comb. 20 (2023), no. 3, 247--257.

\bibitem{perfect1} {\sc Haynes, T. W.; Henning, M. A.,} {\it Perfect Italian domination in trees.} Discrete Appl. Math. 260 (2019), 164--177.

\bibitem{perfect2} {\sc Henning, M. A.; Klostermeyer, W. F.; MacGillivray, G.,}  {\it Perfect Roman domination in trees.} Discrete Appl. Math. 236 (2018), 235--245.
    
\bibitem{Fahimeh} {\sc Khosh-Ahang Ghasr, F.,} {\it On a generalization of Roman domination with more legions.} Discrete Math. Algorithms Appl. 16 (2024), no. 2, Paper No. 2350004, 25 pp.

\bibitem{Fahimeh2} {\sc Khosh-Ahang Ghasr, F.,} {\it Bounds for (strong) Roman $k$-dominations.} Discrete Math. 349 (2026), 115168.

\bibitem{Stewart} {\sc Stewart, I.,} {Defend the Roman Empire!}, Sci. Amer. 281 (1999) 136--139.
\end{thebibliography}
\end{document}